\documentclass[11pt,a4paper,reqno]{amsart}
\usepackage[T1]{fontenc}
\usepackage{lmodern}
\usepackage{amssymb,esint}
\usepackage[width=160mm,height=243mm,headheight=14pt,headsep=7mm,centering]{geometry}
\usepackage[expansion=false]{microtype}
\usepackage{xcolor}
\definecolor{link}{RGB}{22,57,91}
\usepackage[colorlinks=true,allcolors=link,bookmarksnumbered=true,
  pdfauthor={Da Liu and Shujun Shi},
  pdftitle={Liouville theorems for the fractional m-Laplacian with product gradient terms},
  pdfkeywords={Fractional m-Laplacian, Liouville theorem, viscosity solution, supersolution, prescribed infimum},
  pdfsubject={Entire viscosity solutions and the classification of supersolutions with prescribed infimum}]{hyperref}
\usepackage{bookmark}
\newcommand{\resultbookmark}[3]{%
  \IfRefUndefinedExpandable{#2}{}{%
    \bookmark[level=#1,dest={\getrefbykeydefault{#2}{anchor}{}}]%
      {#3}%
  }}

\numberwithin{equation}{section}
\newtheorem{theorem}{Theorem}[section]
\newtheorem{lemma}[theorem]{Lemma}
\newtheorem{corollary}[theorem]{Corollary}
\theoremstyle{remark}
\newtheorem{remark}[theorem]{Remark}
\newcommand{\R}{\mathbb R}
\newcommand{\avint}{\fint}
\newcommand{\eps}{\varepsilon}
\newcommand{\loc}{\mathrm{loc}}
\DeclareMathOperator{\PV}{PV}
\newcommand{\doi}[1]{\href{https://doi.org/#1}{\mbox{doi~\nolinkurl{#1}}}}
\newcommand{\arxiv}[1]{\href{https://arxiv.org/abs/#1}{\mbox{arXiv:#1}}}
\allowdisplaybreaks[1]
\newcommand{\Cc}{\mathcal C}
\newcommand{\step}[1]{\par\smallskip\noindent\textit{#1.}\enspace}
\newcommand{\sph}{\mathbb S^{n-1}}

\title[The fractional $m$-Laplacian with product gradient terms]
{Liouville theorems for the fractional $m$-Laplacian\\ with product gradient terms}

\author{Da Liu}
\address{School of Mathematical Sciences, Harbin Normal University,
Harbin 150025, Heilongjiang Province, China}
\email{\href{mailto:2024400034@stu.hrbnu.edu.cn}{2024400034@stu.hrbnu.edu.cn}}

\author{Shujun Shi}
\address{School of Mathematical Sciences, Harbin Normal University,
Harbin 150025, Heilongjiang Province, China}
\email{\href{mailto:shjshi@hrbnu.edu.cn}{shjshi@hrbnu.edu.cn}}

\makeatletter
\@ifundefined{subjclassname@2020}{%
  \@namedef{subjclassname@2020}{\textup{2020} Mathematics Subject Classification}}{}
\makeatother

\begin{document}
\begin{abstract}
Let $n\ge2$, $m>1$, $0<s<1$, $p\in\R$ and $q>0$.
We prove that every positive continuous viscosity solution of
\[
 (-\Delta_m)^s u=u^p|Du|^q\qquad\text{in }\R^n
\]
is constant under the natural tail integrability assumption.
If $u^p$ is replaced by a positive continuous function $f(u)$,
the same conclusion holds for bounded positive viscosity solutions.
Under a one-sided growth condition on $f$, it extends to all positive
viscosity solutions satisfying the same tail integrability assumption.
For each $M>0$, we establish sharp criteria for the existence of
nonconstant positive viscosity supersolutions of
$(-\Delta_m)^s u=Mu^p|Du|^q$ and classify the admissible infima of
such supersolutions.
When $q=sm=m-1<n$ and the prescribed infimum is positive,
the sharp upper bound on $M$ is attained if and only if $p<0$.
\end{abstract}
\maketitle

\section{Introduction}

Let $n\ge2$, $m>1$, $0<s<1$, $p\in\R$ and $q>0$. We study the equation
\begin{equation}\label{eq:problem}
 (-\Delta_m)^s u=u^p|Du|^q\qquad\text{in }\R^n
\end{equation}
and the associated inequality
\begin{equation}\label{eq:supersol}
 (-\Delta_m)^s u\ge M u^p|Du|^q\qquad\text{in }\R^n,
\end{equation}
where $M>0$, $D$ denotes the Euclidean gradient and $(-\Delta_m)^s$
is the fractional $m$-Laplacian. For $p<0$, we consider only
positive solutions and supersolutions. For $p\ge0$, we also
allow nonnegative ones and set $u^0=1$ even at $u=0$. Write
\[
 J(t)=|t|^{m-2}t \quad (t\ne0),\qquad J(0)=0.
\]
With a fixed normalization $\kappa>0$, the operator is given by
\begin{equation}\label{eq:operator}
 (-\Delta_m)^s v(x)=\kappa\,\PV\int_{\R^n}
 \frac{J(v(x)-v(x+h))}{|h|^{n+sm}}\,dh .
\end{equation}
Here $\PV$ denotes the Cauchy principal value. The tail space is
\[
 L^{m-1}_{sm}(\R^n)=\left\{v\in L^{m-1}_{\loc}(\R^n) \bigg|\
 \int_{\R^n}\frac{|v(y)|^{m-1}}{1+|y|^{n+sm}}\,dy<\infty\right\}.
\]
For $v\in L^{m-1}_{sm}(\R^n)$ of class $C^2$ near $x$, the principal value exists if
$Dv(x)\ne0$ or $2(m-1)>sm$. If $2(m-1)\le sm$ and $Dv(x)=0$, the
principal value may fail to exist even for smooth $v$.
The additional requirements on test functions at such points
are given in Section~\ref{sec:contacts}. We do not assume that $u$ is differentiable.
By a viscosity supersolution of $(-\Delta_m)^s u=Mu^p|Du|^q$,
we mean a function that satisfies \eqref{eq:supersol} in the
viscosity sense.

Does the gradient factor $|Du|^q$ force every positive continuous
viscosity solution of \eqref{eq:problem} to be constant without
any pointwise growth restriction at infinity?
For which $p$, $q$ and $M$ does the equation
$(-\Delta_m)^s u=Mu^p|Du|^q$ admit a nonconstant positive viscosity
supersolution? Can the infimum of such a supersolution be prescribed
arbitrarily?

\subsection{Background and related results}

For $1<m<n$, two critical curves arise in the study of the local equation
\[
 -\Delta_m u=u^p|Du|^q\quad\text{in }\R^n,\qquad
 \Delta_m u=\operatorname{div}(|Du|^{m-2}Du).
\]
The decay of the fundamental solution determines the first critical line
\[
 (n-m)p+(n-1)q=n(m-1).
\]
For $n\ge3$ and $p,q>0$, Chang, Hu and Zhang
\cite[Theorem~1.2]{CHZ} proved that every positive supersolution
below this line is constant.
For $m=2$, see Mitidieri and Pokhozhaev \cite{MP} and
Bidaut-V\'eron, Garc\'ia-Huidobro and V\'eron \cite[Theorem~2.1]{BGV}.
The latter authors also identified the second critical curve
$(n-2)p+(n-1)q=n+\frac{2-q}{1-q}$ for $0<q<1$ by studying radial
solutions \cite[Theorem~D]{BGV} and proved Liouville theorems
using Bernstein methods.
Ma and Wu \cite{MW} extended the range of constancy below the second
critical curve.
For $m=2$, $p>0$ and $q>2$, Filippucci, Pucci and Souplet \cite{FPS}
proved constancy of bounded positive classical solutions.
Lu and Zhu \cite{LZ} treated a class of products $f(u)|Du|^q$ for $q>m$.

Related results hold on complete, connected, noncompact Riemannian
manifolds of dimension $n\ge3$ with nonnegative Ricci curvature.
For the source $u^p|\nabla u|^q$, He, Hu and Wang \cite{HHW}
used Nash--Moser iteration to estimate $|\nabla\log u|$ and proved
constancy of positive $C^1$ solutions when $p+q<(m-1)(n+3)/(n-1)$.
For $m=2$ and $0<q<1/(n-1)$, Dou, Shi, Wu and Zhu \cite{DSWZ}
proved a Liouville theorem for positive $C^3$ solutions with source
$f(u)|\nabla u|^q$ under growth and differential conditions on $f$.
For related gradient estimates and Liouville theorems for quasilinear
equations with additive nonlinearities, see \cite{HMW,HW}.

For $1<m<n$, Wu, Yan and Zhu \cite{WYZ1} proved that every
positive $C^1_{\loc}$ weak solution of the local equation in $\R^n$
is constant if $q\ge m-1$ and $p\in\R$, or if $0<q<m-1$ and
\[
 p+q-m+1<\frac{(m-1)(m-q)^2}{(n-m)(m-1-q)}.
\]
At equality in the latter case, Wu, Yan and Zhu \cite{WYZ2}
showed that every nonconstant locally bounded positive weak
solution is, up to translation and scaling, of the form
\[
 U(x)=C_{n,m,q}\left(1+|x|^{\frac{m-q}{m-1-q}}\right)^{
 -\frac{(n-m)(m-1-q)}{(m-1)(m-q)}},
\]
where $C_{n,m,q}>0$. For $m=2$, the corresponding radial family
was obtained in \cite[Theorem~D]{BGV}.
The maximum of $U$ occurs at the origin, where $DU(0)=0$.
Moreover, $\Delta_m U(0)=0$ since
$|DU|^{m-2}DU=O(|x|^{(m-1)/(m-1-q)})=o(|x|)$ as $x\to0$. A nonconstant continuous viscosity solution of \eqref{eq:problem} cannot
attain its global maximum. At such a point, say the origin, the integral
in \eqref{eq:operator} outside a small ball would be strictly
positive, while the gradient term would vanish. Testing from above
with $u(0)+\eps|x|^\ell$ for a sufficiently large even integer
$\ell$ and letting $\eps\downarrow0$ gives a contradiction.
It remains to exclude unbounded solutions and bounded solutions
that do not attain their supremum.

When $q=0$ with $p>0$ and $n>sm$,
\eqref{eq:problem} gives the fractional Lane--Emden equation
\begin{equation}
	(-\Delta_m)^s u=u^p\qquad\text{in }\R^n.
\end{equation}
There are two critical exponents,
\[
\frac{n(m-1)}{n-sm}\qquad\text{and}\qquad
m_s^*-1,\quad m_s^*=\frac{nm}{n-sm}.
\]
The first is the Serrin exponent for supersolutions. Felmer and
Quaas \cite{FQ} used fundamental solutions as barriers for nonlinear
integral operators. For the fractional $m$-Laplacian, Del Pezzo and
Quaas \cite{DQ} found the fundamental solution, proved that nonnegative
continuous viscosity supersolutions vanish below the Serrin exponent
and constructed positive supersolutions above it.
Liu \cite{Liu} proved that nonnegative weak supersolutions
vanish almost everywhere at or below this exponent and constructed
a positive pointwise supersolution above it. At $p=m_s^*-1$, positive extremals for the fractional Sobolev
inequality yield weak solutions of the equation after a suitable rescaling
\cite[Proposition~3.1]{BMS}. Wang and Xie \cite{WX}
proved that nonnegative entire weak solutions vanish almost
everywhere for $0<p<m_s^*-1$. For $m=2$, the critical family
contains a multiple of $(1+|x|^2)^{-(n-2s)/2}$. See Chen, Li
and Ou \cite{CLO} for the corresponding integral equation.
For $(-\Delta)^s u=f(u)$, Li, Xu, Yang and Zhuo
\cite[Theorem~1.3]{LXYZ} used moving spheres to classify positive
$C^{1,1}_{\loc}$ solutions in the tail space when $f\ge0$ is
locally bounded and $f(t)/t^{(n+2s)/(n-2s)}$ is nonincreasing.

Barrios and Del Pezzo \cite{BDP} studied positive supersolutions
of $(-\Delta)^s u+|Du|^q=\lambda f(u)$ in exterior domains.
For \eqref{eq:problem} with $m=2$, Biswas, Quaas and Topp
\cite[Theorem~1.4]{BQT} proved constancy of bounded positive
viscosity solutions for $s>1/2$, $p>0$ and $q>2s$ in a more general
nonlocal setting. For $p=0$, $q>1$ and any $m>1$, applying
the theorem of Biswas, Sen and Topp \cite[Theorem~1.4]{BST} to $-u$
with Hamiltonian $H(\xi)=\kappa^{-1}|\xi|^q$ shows that every bounded
viscosity solution of \eqref{eq:problem} is constant.

To describe the known results for \eqref{eq:supersol}, assume $n>sm$ and set
\begin{equation}\label{eq:notation}
 S(p,q):=(n-sm)p+(n-sm+m-1)q .
\end{equation}
For $m<n$, setting $s=1$ formally in $S(p,q)=n(m-1)$ gives the first
critical line of the local problem.
The power $|x|^{-\frac{n-sm}{m-1}}$ is fractional $m$-harmonic away from the origin
\cite{DQ}. By iterating lower bounds at infinity, Bhakta, Biswas and Sen
\cite[Theorem~1.1]{BBS} proved that every nonnegative viscosity
supersolution of $(-\Delta_m)^s u=u^p|Du|^q$ is constant when
$p\ge0$, $\kappa=1$ and
\begin{equation}\label{eq:BBS}
 S(p,q)<n(m-1),\qquad
 \begin{cases}
  q\le m-1 &\text{if }sm>m-1,\\
  q<sm &\text{if }sm\le m-1.
 \end{cases}
\end{equation}
They asked whether the additional restriction on $q$ could be
dropped for nonnegative supersolutions and noted that their method
leaves the case $S(p,q)=n(m-1)$ open \cite[Remark~1.3]{BBS}.

\subsection{Main results}

Throughout the paper, we assume that $n\ge2$, $m>1$,
$0<s<1$ and $\kappa>0$.

\begin{theorem}\label{thm:main}
Let $p\in\R$ and $q>0$. If $u\in C(\R^n)\cap L^{m-1}_{sm}(\R^n)$ is a positive viscosity solution of \eqref{eq:problem}, then $u$ is constant. For $p\ge0$, the conclusion holds for nonnegative solutions as well.
\end{theorem}

Thus the second critical curve of the local problem has no
counterpart for \eqref{eq:problem} in this solution class.
No pointwise growth bound at infinity is required. The proof
also applies to equations of the form
\begin{equation}\label{eq:general}
 (-\Delta_m)^s u=f(u)|Du|^q\qquad\text{in }\R^n .
\end{equation}

\begin{theorem}\label{thm:general}
Let $q>0$ and let $f$ be positive and continuous on $(0,\infty)$.
Every bounded positive continuous viscosity solution of
\eqref{eq:general} is constant. For positive viscosity solutions
in $C(\R^n)\cap L^{m-1}_{sm}(\R^n)$, the boundedness assumption
can be dropped when $n\le sm$. When $n>sm$, the same conclusion
holds without boundedness if there exists
$0\le\theta<\frac{m-1}{n-sm}\min\{q,sm\}$ such that for every
$\lambda>1$ there exists $C_\lambda>0$ for which
\begin{equation}\label{eq:coef}
 f(t)\le C_\lambda r^\theta f(r)
 \qquad\text{whenever }1\le r\le t\le\lambda r.
\end{equation}
\end{theorem}
Condition \eqref{eq:coef} holds with $\theta=0$ if $f$ is eventually
nonincreasing or $f(t)=t^p(\log(2+t))^b$ with $p,b\in\R$.
For any admissible $\theta>0$, $f(t)=1+t^\theta\sin^2t$ satisfies
\eqref{eq:coef} with $C_\lambda=1+\lambda^\theta$.
Taking $r=j\pi$ and $t=r+\pi/2$ and letting $j\to\infty$ rules out any smaller exponent.

We turn to \eqref{eq:supersol}. If $n\le sm$,
Lemma~\ref{lem:barrier} gives constancy even for nonnegative
supersolutions of $(-\Delta_m)^s u=0$. We therefore assume
$n>sm$ in Theorems~\ref{thm:super}--\ref{thm:floor}.
With $S$ as in \eqref{eq:notation}, two scalings identify the critical lines.
For $b,\lambda>0$, the scaling $u(x)\mapsto bu(\lambda x)$
replaces $M$ by $Mb^{m-1-p-q}\lambda^{sm-q}$.
With $b=1$, it preserves $M$ for all $\lambda>0$ precisely when
$q=sm$. With $b=\lambda^{\frac{n-sm}{m-1}}$, it fixes the fundamental
solution and preserves $M$ for all $\lambda>0$ precisely when
$S(p,q)=n(m-1)$, since
\begin{equation}\label{eq:crit}
	S(p,q)-n(m-1)=(n-sm)(p+q-m+1)-(m-1)(sm-q).
\end{equation}
For $t\in\R$, write $t_+=\max\{t,0\}$.

\begin{samepage}
\begin{theorem}\label{thm:super}
Let $n>sm$, $p\in\R$, $M>0$ and $0<q<sm$.
Every positive viscosity supersolution of $(-\Delta_m)^s u=Mu^p|Du|^q$ is constant if and only if
\begin{equation}\label{eq:serrin}
S(p_+,q)= (n-sm)p_++(n-sm+m-1)q\le n(m-1) .
\end{equation}
If the reverse strict inequality holds, then there is a bounded
nonconstant positive continuous supersolution.
A nonconstant positive supersolution with infimum zero exists
if and only if $S(p,q)>n(m-1)$.
\end{theorem}
\end{samepage}

For supersolutions with infimum zero and $0<q<sm$, the critical line
$S(p,q)=n(m-1)$ can be written as
$p=m-1-q+\frac{(m-1)(sm-q)}{n-sm}$ by \eqref{eq:crit}.
As $q\downarrow0$, this expression tends to the Serrin exponent
$n(m-1)/(n-sm)$. For the equation, Theorem~\ref{thm:main} gives
constancy on both sides of the line and at equality for every $q>0$.

Subtracting the infimum from a nonconstant positive supersolution
preserves \eqref{eq:supersol} for $p\ge0$. For $p<0$, subtracting
a positive infimum increases the coefficient $u^p$.
In particular, if $p<0$, $0<q<sm$
and $S(p,q)\le n(m-1)<S(0,q)$, nonconstant positive supersolutions
exist, and each has strictly positive infimum.

For $q\ge sm$, the criteria involve the fractional $m$-Laplacian
of a power. Fix a unit vector $e$ and set $K(z)=\kappa|e-z|^{-n-sm}$.
The following integrals are independent of $e$ by rotation invariance
and are also defined when $n\le sm$.
\begin{align}
 \Cc(\beta)&=\int_{|z|>1}(1-|z|^{-\beta})^{m-1}
              (1-|z|^{(m-1)\beta+sm-n})K(z)\,dz,
         \quad 0<\beta<n/(m-1),\label{eq:C}\\
 \Lambda&=\int_{|z|>1}(\log |z|)^{m-1}(1-|z|^{sm-n})K(z)\,dz .
 \label{eq:Lambda}
\end{align}
Then $(-\Delta_m)^s |x|^{-\beta}=\Cc(\beta)|x|^{-(m-1)\beta-sm}$ for $x\ne0$.
When $n>sm$ and $sm<m-1$, set
\begin{equation}\label{eq:threshold}
 M_*=\max_{0<\beta<\frac{n-sm}{m-1}}\frac{\Cc(\beta)}{\beta^{sm}}.
\end{equation}

\begin{theorem}\label{thm:rest}
Let $n>sm$, $p\in\R$ and $M>0$. If $q>sm$, then there is
a nonconstant positive viscosity supersolution of $(-\Delta_m)^s u=Mu^p|Du|^q$.
If $q=sm$, then such a supersolution exists if and only if the
corresponding condition below holds.
\begin{enumerate}
 \item[\rm(i)] If $sm>m-1$, there is no restriction on $p$ or $M$.
 \item[\rm(ii)] If $sm=m-1$, either $p\ne0$, or $p=0$ and $M<\Lambda$.
 \item[\rm(iii)] If $sm<m-1$, either $p>m-1-sm$, or
 $p=m-1-sm$ and $M\le M_*$.
\end{enumerate}
In all cases of existence the supersolution can be chosen bounded
and continuous.
\end{theorem}

\resultbookmark{3}{thm:main}{Theorem \getrefnumber{thm:main}. Entire solutions}
\resultbookmark{3}{thm:general}{Theorem \getrefnumber{thm:general}. General coefficients}
\resultbookmark{3}{thm:super}{Theorem \getrefnumber{thm:super}. Supersolutions below the critical gradient exponent}
\resultbookmark{3}{thm:rest}{Theorem \getrefnumber{thm:rest}. Supersolutions at and above the critical gradient exponent}

For $n>sm$, the two critical lines intersect at $q=sm$ and
$p=m-1-sm$, where $M$ is invariant under both dilations
and changes of amplitude. At this intersection, the admissible
values of $M$ form the interval $(0,M_*]$ if $sm<m-1$,
$(0,\Lambda)$ if $sm=m-1$, and $(0,\infty)$ if $sm>m-1$.
More generally, for $q=sm=m-1<n$ and a positive continuous function
$f$ on $(0,\infty)$, Corollary~\ref{cor:general} shows that
$(-\Delta_m)^s u=Mf(u)|Du|^{m-1}$ admits a
nonconstant positive supersolution if and only if
$M\inf_{t>0}f(t)<\Lambda$.

Theorems~\ref{thm:super} and~\ref{thm:rest} answer the question
raised by Bhakta, Biswas and Sen \cite[Remark~1.3]{BBS}
concerning the additional restriction on $q$ in \eqref{eq:BBS}.
For $n>sm$, $p\ge0$ and $S(p,q)<n(m-1)$, a nonconstant nonnegative
supersolution exists if and only if $q>sm$.
Since
\[
S(0,sm)-n(m-1)=(sm-m+1)(n-sm),
\]
the restriction on $q$ can be removed when $sm\ge m-1$.
When $sm<m-1$, however, there exist $p>0$ and $q>sm$
such that $S(p,q)<n(m-1)$, and a nonconstant positive
supersolution exists for every $M>0$.
An \hyperref[rem:example]{explicit counterexample} with
$M=\kappa=1$ is given after the proof of
Theorem~\ref{thm:rest}.

On the critical line $S(p,q)=n(m-1)$ with $p\ge0$, every
nonnegative supersolution is constant if $sm>m-1$.
If $sm=m-1$, the only exception occurs when $p=0$, $q=m-1$
and $M<\Lambda$. If $sm<m-1$, a nonconstant positive supersolution
exists precisely when $q>sm$ or when $q=sm$ and $M\le M_*$.

Theorems~\ref{thm:super} and~\ref{thm:rest} determine when
nonconstant positive supersolutions exist. We now ask which
values their infima can take. Adding a positive constant to $u$
preserves the fractional $m$-Laplacian and the gradient of each
translated test function, but changes $u^p$ whenever $p\ne0$.

\begin{samepage}
\begin{theorem}\label{thm:floor}
Let $n>sm$, $p\in\R$, $q>0$, $M>0$ and $u_*\ge0$.
The equation $(-\Delta_m)^s u=Mu^p|Du|^q$ in $\R^n$ admits a nonconstant
positive viscosity supersolution with infimum $u_*$ if and only if
the corresponding condition in the table holds.
\[
\renewcommand{\arraystretch}{1.4}
\begin{array}{c|c|c}
	& u_*=0 & u_*>0\\ \hline
	0<q<sm & S(p,q)>n(m-1) & S(0,q)>n(m-1)\\
	q=sm<m-1 &
	\begin{gathered}
		\rule{0pt}{1.0em}p>m-1-sm\\[-4pt]
		\text{or}\\[-4pt]
		p=m-1-sm\ \text{and}\ M\le M_*
		\rule[-0.2em]{0pt}{0pt}
	\end{gathered}
	& \text{never}\\
	q=sm=m-1 &
	\begin{gathered}
		\rule{0pt}{1.0em}p>0\\[-4pt]
		\text{or}\\[-4pt]
		p=0\ \text{and}\ M<\Lambda
		\rule[-0.2em]{0pt}{0pt}
	\end{gathered}
	&
	\begin{gathered}
		\rule{0pt}{1.0em}p<0\ \text{and}\ Mu_*^p\le\Lambda\\[-4pt]
		\text{or}\\[-4pt]
		p\ge0\ \text{and}\ Mu_*^p<\Lambda
		\rule[-0.2em]{0pt}{0pt}
	\end{gathered}\\
	q=sm>m-1 & \text{always} & \text{always}\\[3pt]
	q>sm & \text{always} & \text{always}
\end{array}
\]
In all cases of existence the supersolution can be chosen bounded,
continuous and radially nonincreasing, with limit $u_*$ at infinity.
\end{theorem}
\end{samepage}
\resultbookmark{3}{thm:floor}{Theorem \getrefnumber{thm:floor}. Supersolutions with prescribed infimum}

For $0<q<sm$, the existence criterion for a prescribed positive
infimum is independent of $p$. When $sm=m-1$, the thresholds
$S(0,q)=n(m-1)$ and $q=sm$ coincide. At $q=sm=m-1$, for fixed
$u_*>0$, the sharp upper bound $\Lambda u_*^{-p}$ on $M$ is attained
if and only if $p<0$.

For the planar half-Laplacian with Fourier symbol $|\xi|$,
we have $\Lambda=1$ (see Section~\ref{sec:powers}). For $q=1$,
let $\mathcal I_p(M)$ denote the set of infima of nonconstant
positive viscosity supersolutions of $(-\Delta)^{1/2}u=Mu^p|Du|$.
Taking $M=1$ in Theorem~\ref{thm:floor} gives
\[
 \mathcal I_{-1}(1)=[1,\infty),\qquad
 \mathcal I_0(1)=\varnothing,\qquad
 \mathcal I_1(1)=[0,1).
\]
In all three cases, Theorem~\ref{thm:main} implies that every
positive continuous viscosity solution of the equation is constant.

\subsection{Main ideas of the proofs}

For a positive supersolution $v$ and a fixed $x\in\R^n$,
we consider the infimal convolution
\[
 V_x(t)=\min_{y\in\R^n}\left(v(y)+\frac{|x-y|^\ell}{t^\ell}\right),
 \qquad t>0,
\]
where $\ell$ is a sufficiently large even integer.
See \cite[Section~4.1]{BI} for related constructions.
Testing from below at a minimizer gives a differential inequality
in $t$ for $V_x$, a nonincreasing function with limits $v(x)$ at
zero and $\inf v$ at infinity.

For solutions, upper and lower tests bound the same ball average
of $v^{m-1}$ and give $V_x(T)\ge c_0v(x)$ at a suitable scale $T$.
In the unbounded case we choose $x$ and $T$ together. Using $y=0$
as a competitor gives a later scale $T'$ with $V_x(T')=c_0v(x)/2$.
Yet integration of the differential inequality yields
$\log(V_x(T)/V_x(T'))=o(1)$ as $v(x)\to\infty$, contradicting
the lower bound $\log 2$. 
For supersolutions with $0<q<sm$ and $\inf v=0$, the bounds on
$\min_{\overline B_R}v$ have the same order on the critical line
$S(p,q)=n(m-1)$. After rescaling at infinity, we construct lower
tests from a multiple of the fundamental solution and use Fatou's
lemma to estimate the exterior integral. For $q=sm<m-1$, we compare
a radial barrier with a power having the same logarithmic slope
at the contact point. For $q=sm=m-1$, a strict logarithmic
comparison excludes $M=\Lambda$ when $p=0$.

In two cases of Theorem~\ref{thm:floor}, no single shifted truncated
power suffices (see Remark~\ref{rem:singlepower}). We take the
lower envelope of a sequence of such functions. Locally this envelope is a finite minimum, so every lower
test touches one of the functions. Replacing its exterior values
by those of the envelope can only increase the operator.

The paper is organized as follows.
In Section~\ref{sec:contacts}, we establish some preliminary estimates.
In Section~\ref{sec:main}, we prove Theorem~\ref{thm:general}
and derive Theorem~\ref{thm:main} as a consequence.
Sections~\ref{sec:super}--\ref{sec:floor} are devoted to the proofs
of Theorems~\ref{thm:super}--\ref{thm:floor}, respectively.

\section{Preliminaries and contact estimates}\label{sec:contacts}

\subsection{Viscosity inequalities}

We write $B_R(x)$ for the open ball of radius $R$ centered at $x$
and $B_R=B_R(0)$. We follow the local test function approach
of \cite{KKL,BBS} and impose the full tail integrability condition
on the function being tested. Let $v\in L^{m-1}_{sm}(\R^n)$ be
finite everywhere. A function $\phi$ touches $v$ from below
at $x$ in $B_\rho(x)$ if $\phi(x)=v(x)$ and $\phi\le v$ in the
ball. For a contact from above we require $\phi\ge v$ instead.
In either case, we define
\begin{align*}
 (-\Delta_m)^s[\phi,v](x,\rho)
 &=\kappa\,\PV\int_{|h|<\rho}
 \frac{J(\phi(x)-\phi(x+h))}{|h|^{n+sm}}\,dh\\
 &\quad+\kappa\int_{|h|\ge\rho}
 \frac{J(v(x)-v(x+h))}{|h|^{n+sm}}\,dh .
\end{align*}
We assume that $\phi$ is of class $C^2$ in a neighborhood
of the closed ball. If $2(m-1)>sm$ or $D\phi(x)\ne0$,
no further assumption is required.
If $2(m-1)\le sm$ and $D\phi(x)=0$, we further require
that $x$ be an isolated critical point of $\phi$ and that
$\phi$ be of class $C^2_\eta$ near $x$ for some
$\eta>\frac{sm}{m-1}$.
Here, by $\phi\in C^2_\eta$ near an isolated critical point
$x$, we mean that there exist constants $c,C>0$ and $r>0$
such that
\[
|D\phi(z)|\ge c|z-x|^{\eta-1},\qquad
|D^2\phi(z)|\le C|z-x|^{\eta-2}
\]
for all $z\in B_r(x)\setminus\{x\}$.
In particular, $|\phi(z)-\phi(x)|\le C|z-x|^\eta$
near $x$.

A finite lower semicontinuous function $v\in L^{m-1}_{sm}(\R^n)$
is a viscosity supersolution of $(-\Delta_m)^s v=F(x,v,Dv)$ in $\R^n$
if $(-\Delta_m)^s[\phi,v](x,\rho)\ge F(x,v(x),D\phi(x))$ whenever
an admissible test function $\phi$ touches $v$ from below at $x$
in $B_\rho(x)$. A viscosity subsolution is defined analogously
by requiring upper semicontinuity, using tests from above and
reversing the inequality. A continuous function is a viscosity
solution if it is both a viscosity supersolution and a viscosity
subsolution.

Two consequences of the monotonicity of $J$
will be used repeatedly. At a lower contact, shrinking the test ball
replaces $\phi$ by $v\ge\phi$ on the intervening annulus, so
$(-\Delta_m)^s[\phi,v](x,\rho)$ can only decrease. At an upper
contact the inequality is reversed. It therefore suffices to test
at all sufficiently small radii. At a fixed lower contact, decreasing
the exterior values can only increase the operator.
In particular, if $\phi\le v$ globally and $\phi$ has
a finite tail and a principal value at $x$, then
$(-\Delta_m)^s[\phi,v](x,\rho)\le(-\Delta_m)^s\phi(x)$.

We fix an even integer $\ell$ and an exponent $\chi$ such that
\begin{equation}\label{eq:ell}
 \ell\ge2,\qquad \ell(m-1)\ge m,\qquad \chi=\frac{\ell}{\ell-1}.
\end{equation}
In particular, $\ell(m-1)>sm$, and $P(z)=|z|^\ell$ is admissible at
zero. We use this polynomial only inside the test ball.
If $v\ge0$, $(-\Delta_m)^s v\ge0$ and $v(x)=0$, testing with
$-\eps P(\cdot-x)$ at $x$ gives
\[
 \int_{|h|\ge\rho}\frac{v(x+h)^{m-1}}{|h|^{n+sm}}\,dh
 \le\frac{|\sph|}{\ell(m-1)-sm}\eps^{m-1}\rho^{\ell(m-1)-sm}.
\]
First let $\eps\downarrow0$ and then $\rho\downarrow0$.
Lower semicontinuity gives $v\equiv0$. In particular, if $u$ is
nonconstant, bounded below and satisfies $(-\Delta_m)^s u\ge0$, then
$u-\inf_{\R^n}u>0$.

We shall move the point of contact while keeping the polynomial
fixed. The estimate below remains uniform as this point approaches
the critical point of $P$. In what follows,
$c,C>0$ may change from line to line. Unless specified otherwise,
constants in the contact estimates depend only on $n,m,s,\kappa$,
the choice of $\ell$ and, where applicable, $q$. We use
$\avint_D w=|D|^{-1}\int_D w$ for integral averages.

\begin{lemma}\label{lem:pv}
If $|\xi|\le1$ and $0<\rho\le1$, then
\begin{equation}\label{eq:pv}
 \left|\PV\int_{|h|<\rho}
 \frac{J(P(\xi+h)-P(\xi))}{|h|^{n+sm}}\,dh\right|
 \le C\rho^{m-sm}.
\end{equation}
The same estimate holds for a family of $C^2$ functions whose
$C^2$ norms on the test balls are uniformly bounded and whose
gradients at the centers are uniformly bounded away from zero.
The constant may also depend on these two bounds.
\end{lemma}
\begin{proof}
We need a bound that remains uniform as $\xi\to0$. Write
$h=t\omega$. It suffices to bound the absolute value of the
angular integral by $Ct^m$, since $m>sm$. When $t$ is small
compared with $|\xi|$, we use the cancellation of the linear
term. We first estimate the error in this cancellation.

For a unit vector $e$ and a measurable function
$E$ on $\sph$ with $|E|\le b\le C_0$, we have
\begin{equation}\label{eq:angular}
 \int_{\sph}|J(e\cdot\omega+E(\omega))-J(e\cdot\omega)|\,d\omega\le Cb .
\end{equation}
For $0<b<1/4$ the band $|e\cdot\omega|\le2b$ has measure $O(b)$
and contributes at most $Cb^{m}$. Off this band the integrand is
at most $Cb|e\cdot\omega|^{m-2}$, which is integrable since $m>1$.
For $1/4\le b\le C_0$ boundedness gives the estimate with a
constant depending on $C_0$.

Set $r=|\xi|$. When $0<t<r/2$ the increment is
$\ell r^{\ell-1}t(e\cdot\omega+O(t/r))$ with $e=\xi/r$.
The contribution of $J(e\cdot\omega)$ integrates to zero.
By \eqref{eq:angular}, the absolute value of the angular integral
of the nonlinear increment is at most
\[
 C(r^{\ell-1}t)^{m-1}\,\frac{t}{r}
 =Cr^{\ell(m-1)-m}t^m\le Ct^m
\]
by \eqref{eq:ell}. For $r/2\le t\le1$, the numerator is bounded
by $Ct^{\ell(m-1)}\le Ct^m$. This includes $r=0$.
Integration against $t^{-1-sm}\,dt$ proves \eqref{eq:pv}.
For the last assertion, Taylor's formula gives an angular error of
order $t$ after division by $t$ times the gradient magnitude at
the center. The same argument applies.
\end{proof}

\subsection{The lower contact}

Let $v$ be positive, finite and lower semicontinuous in $\R^n$,
with $v\in L^{m-1}_{sm}(\R^n)$. Fix $x$ and define
\begin{equation}\label{eq:inf}
 V_x(t)=\min_{y\in\R^n}\left(v(y)+\frac{|x-y|^\ell}{t^\ell}\right),
 \qquad t>0 .
\end{equation}
The minimum is attained by lower semicontinuity and coercivity.
Every minimizer $y$ satisfies
$|x-y|\le t V_x(t)^{1/\ell}\le t v(x)^{1/\ell}$.
Thus, on any compact subinterval of $(0,\infty)$, all minimizers
lie in a fixed ball, where the functions
$t\mapsto v(y)+|x-y|^\ell/t^\ell$ have a common Lipschitz bound.
Hence $V_x$ is locally Lipschitz. It is nonincreasing and satisfies
\[
 \lim_{t\downarrow0}V_x(t)=v(x),\qquad
 \lim_{t\to\infty}V_x(t)=\inf_{\R^n}v.
\]
The first limit follows from lower semicontinuity. For the second,
fix $y$ in \eqref{eq:inf}, let $t\to\infty$ and then take the
infimum over $y$. For any minimizer $y$, set
\[
 V=V_x(t),\qquad r=tV^{1/\ell},\qquad
 \xi=\frac{y-x}{r},\qquad w(z)=\frac{v(x+rz)}{V}.
\]
Then $|\xi|\le1$, $w\ge1-P$ and $w(\xi)=1-P(\xi)$.
Thus $1-P$ touches $w$ from below at $\xi$ in every ball centered
there. The point $\xi$ may vary with $t$, but the test function
is always the same.

\begin{samepage}
\begin{lemma}\label{lem:lower}
Let $v$ be as above and suppose that $(-\Delta_m)^s v\ge0$
in $\R^n$ in the viscosity sense. For every $t>0$ and every
minimizer $y$ in \eqref{eq:inf}, we have
\begin{equation}\label{eq:height}
 c_1 V\le v(y)\le V,\qquad
 \avint_{B_R(x)}v^{m-1}\le C V^{m-1}(R/r)^{sm},\quad R\ge r.
\end{equation}
Consequently, for $A=v(x)$ and $T=R/A^{1/\ell}$,
\begin{equation}\label{eq:bridge}
 \avint_{B_R(x)}v^{m-1}\le C V_x(T)^{m-1-sm/\ell}A^{sm/\ell}
 \le CA^{m-1},\qquad R>0.
\end{equation}
If in addition $(-\Delta_m)^s v\ge f(v)|Dv|^q$ with $q>0$ and $f>0$, then at every
point of differentiability of $V_x$,
\begin{equation}\label{eq:scalar}
 0\le-\frac{tV_x'(t)}{V}=\ell|\xi|^\ell
 \le C\left[f(v(y))V^{q-m+1}(tV^{1/\ell})^{sm-q}\right]^{-\chi/q}.
\end{equation}
\end{lemma}
\end{samepage}

\begin{proof}
Testing $w$ from below with $1-P$ in $B_\rho(\xi)$ and using
Lemma~\ref{lem:pv} together with
$J(t-b)\le Ct^{m-1}-cb^{m-1}$ for $t,b\ge0$, we obtain
\begin{equation}\label{eq:tail}
 \int_{|z-\xi|\ge\rho}\frac{w(z)^{m-1}}{|z-\xi|^{n+sm}}\,dz
 \le C\big(\rho^{m-sm}+w(\xi)^{m-1}\rho^{-sm}\big)
 \qquad(0<\rho\le1).
\end{equation}
For $\rho<1/4$, the set $B_{1/2}\setminus B_\rho(\xi)$ has
measure at least $|B_{1/2}|-|B_{1/4}|$. There $w\ge1-2^{-\ell}$
and $|z-\xi|\le3/2$. Thus the left-hand side has a positive lower
bound independent of $\rho$ and $\xi$. Fix $\rho$ so small that the term
$C\rho^{m-sm}$ accounts for at most half this lower bound.
It follows that $w(\xi)\ge c_1$, or equivalently $v(y)\ge c_1V$.

Restricting the integral in \eqref{eq:tail} to a single annulus gives
\[
 \int_{\rho<|z-\xi|<2\rho}w^{m-1}
 \le C\rho^n\big(\rho^m+w(\xi)^{m-1}\big)\le C\rho^n .
\]
Summing over $\rho=2^{-j}$, $j\ge1$, gives
$\int_{B_1(\xi)}w^{m-1}\le C$. For $L\ge1$, use \eqref{eq:tail}
with $\rho=1$ on $B_L\setminus B_1(\xi)$ to obtain
$\int_{B_L}w^{m-1}\le C L^{n+sm}$. Taking $L=R/r$ and scaling back to $v$ gives the second estimate
in \eqref{eq:height}.

For a given $R>0$, we can now choose $t$ so that $r\le R$.
Indeed, for $t=T=R/A^{1/\ell}$ we have $V_x(T)\le A$ and
$R/r=(A/V_x(T))^{1/\ell}$. This proves \eqref{eq:bridge} since
$m-1-sm/\ell>0$.

We now use the full inequality $(-\Delta_m)^s v\ge f(v)|Dv|^q$.
Under the change of variables $w(z)=v(x+rz)/V$, the operator
acquires the factor $r^{sm}/V^{m-1}$ and the gradient the factor
$r/V$. Taking $\rho=1$ in the lower test gives
\[
 f(v(y))V^{q-m+1}r^{sm-q}\ell^q|\xi|^{(\ell-1)q}\le C.
\]
Indeed, $w\ge0$ and $w(\xi)\le1$ bound the positive part of the
exterior integral.

Fix a differentiability point $t$ of $V_x$ and any minimizer $y$
at this scale. Keeping $y$ fixed, we see that the function
$\tau\mapsto v(y)+|x-y|^\ell/\tau^\ell$ touches $V_x$ from above
at $t$. Equating the derivatives gives
\[
 -\frac{tV_x'(t)}{V}
 =\ell\frac{|x-y|^\ell}{t^\ell V}=\ell|\xi|^\ell .
\]
This identity holds for every minimizer at the same $t$.
Raising the estimate for $|\xi|^{(\ell-1)q}$ to the power
$\chi/q$ proves \eqref{eq:scalar}, since $(\ell-1)\chi=\ell$.
\end{proof}

For finite nonnegative lower semicontinuous functions, the full
tail condition follows from the lower tests for $(-\Delta_m)^s v\ge0$.
For this observation alone, we initially allow the exterior
integral at a lower contact to be $-\infty$. Its positive part
is finite since $v\ge0$. Fix $x$ and let $y_0$ minimize
$v(y)+|y-x|^\ell$. The polynomial
$\phi(y)=v(y_0)+|y_0-x|^\ell-|y-x|^\ell$ is an admissible lower
test at $y_0$. The lower inequality rules out an infinite negative part.
If $y_0=x$, we use Lemma~\ref{lem:pv} at the origin. Otherwise
the test has nonzero gradient at $y_0$, so the last assertion of
the lemma applies with a constant depending on $x$ and $y_0$.
As in \eqref{eq:tail}, for all sufficiently small $\rho>0$ we obtain
\[
 \int_{|y-y_0|\ge\rho}\frac{v(y)^{m-1}}{|y-y_0|^{n+sm}}\,dy
 \le C_{x,y_0}\big(\rho^{m-sm}+v(y_0)^{m-1}\rho^{-sm}\big).
\]
Thus $\int_{\rho<|y-y_0|<2\rho}v^{m-1}\le C\rho^n$. Summing inward
gives local integrability of $v^{m-1}$ near $y_0$. Keeping one fixed
exterior integral gives $v\in L^{m-1}_{sm}(\R^n)$.

\subsection{The upper contact}

The last inequality in \eqref{eq:bridge} controls the contribution
of distant points to an upper test. Near a local maximum, the same
test limits the measure of the set where $v$ is small. This gives
a lower bound for the average of $v^{m-1}$. We then return to the
\emph{first} inequality in \eqref{eq:bridge}, which retains the
factor $V_x(T)^{m-1-sm/\ell}$, to bound $V_x(T)$ from below.

\begin{samepage}
\begin{lemma}\label{lem:upper}
Let $v\in C(\R^n)\cap L^{m-1}_{sm}(\R^n)$ be positive and satisfy
$(-\Delta_m)^s v\ge0$ in the viscosity sense. Fix $q>0$, $x\in\R^n$
and $R>0$. Set $A=v(x)$, $W(z)=v(x+Rz)/A$ and $T=R/A^{1/\ell}$.
There exist $L>2$, $\delta_*,\gamma_0>0$ and $c_0\in(0,1)$,
depending only on the data in the contact estimates, with the
following property. Suppose $0<\delta\le\delta_*$ and
$\sup_{B_L}W\le1+\delta$. Assume that for some $B\ge0$ with
$B\delta^q\le\gamma_0$, the inequality $(-\Delta_m)^s W\le B|DW|^q$
holds at every upper contact in $B_1$ where $1\le W\le1+\delta$.
Then
\begin{equation}\label{eq:upper}
 \avint_{B_R(x)} v^{m-1}\ge c A^{m-1},\qquad V_x(T)\ge c_0A .
\end{equation}
\end{lemma}
\end{samepage}

\begin{proof}
By \eqref{eq:bridge}, it suffices to bound the average of $W^{m-1}$
over $B_1$ from below. We show that $W>1/2$ on a set of measure
bounded away from zero. Let $z_0$ maximize $W-2^\ell\delta P$ on $\overline B_1$.
Comparison with the origin gives
$1+2^\ell\delta|z_0|^\ell\le W(z_0)\le1+\delta$, so $|z_0|\le1/2$.
The function $\phi(z)=W(z_0)+2^\ell\delta(P(z)-P(z_0))$
touches $W$ from above at $z_0$. Hence
\[
 (-\Delta_m)^s[\phi,W](z_0,1/8)\le B|D\phi(z_0)|^q\le CB\delta^q .
\]

To bound the same expression from below, split the integral into
three regions. In $B_{1/8}(z_0)$, Lemma~\ref{lem:pv} bounds the
contribution of the test from below by $-C\delta^{m-1}$.
For $|z|\ge L$ we have $|z-z_0|\ge3|z|/4$. The last inequality in
\eqref{eq:bridge} gives $\avint_{B_t}W^{m-1}\le C$ for every $t>0$.
Summing over $2^jL\le|z|<2^{j+1}L$, $j\ge0$, bounds the contribution
of $B_L^c$ from below by $-CL^{-sm}$.

On $B_L\setminus B_{1/8}(z_0)$ we have $W(z_0)-W(z)\ge-\delta$,
so the negative part contributes at most $C\delta^{m-1}$.
On the subset of $E=B_1\setminus B_{1/8}(z_0)$ where $W\le1/2$,
the integrand is bounded below by a positive constant.
Combining the three bounds with the upper test gives
\[
 |E\cap\{W\le1/2\}|\le C(\delta^{m-1}+L^{-sm}+B\delta^q).
\]
First choose $L$ large, then $\delta_*$ and $\gamma_0$ small enough to
make this less than $|E|/2$. Thus $\avint_{B_1}W^{m-1}\ge c$.
Scaling back to $v$ and using the first inequality in
\eqref{eq:bridge} at the same center and radius, we obtain
\[
 c A^{m-1}\le C V_x(T)^{m-1-sm/\ell}A^{sm/\ell}.
\]
Since $m-1-sm/\ell>0$, this proves \eqref{eq:upper}.
\end{proof}

\subsection{Powers and a lower bound at all scales}\label{sec:powers}

For $sm\ne n$, the power formula below agrees with that of
Del Pezzo and Quaas \cite[Theorem~1.1(a)]{DQ} after reversing
the sign of the exponent and matching the normalization.
At $sm=n$ they obtain the logarithmic fundamental solution
\cite[Theorem~1.1(b)]{DQ}. We derive both formulas by inversion
for all $m$ and $s$ under consideration. This also identifies
the two constants in Theorem~\ref{thm:rest} in the same
normalization.

\begin{lemma}\label{lem:powers}
	Let $n\ge2$, $m>1$ and $0<s<1$. For every
	$0<\beta<\frac{n}{m-1}$ and $x\in\R^n\setminus\{0\}$, we have
	\begin{equation}\label{eq:powerlaw}
		(-\Delta_m)^s |x|^{-\beta}=\Cc(\beta)|x|^{-(m-1)\beta-sm},
		\qquad (-\Delta_m)^s(-\log|x|)=\Lambda |x|^{-sm},
	\end{equation}
	where $\Cc(\beta)$ and $\Lambda$ are defined by \eqref{eq:C}
	and \eqref{eq:Lambda}, respectively. Moreover, there exists
	a function $\psi\in C^\infty(\R^n)$ such that
	$\psi(x)=-\log|x|$ for $|x|\ge2$ and
	\begin{equation}\label{eq:strictlog}
		(-\Delta_m)^s\psi(x)<\Lambda |x|^{-sm}
		\quad\text{for all sufficiently large }|x|.
	\end{equation}
	If $n>sm$, then $\Cc(\beta)>0$ for
	$0<\beta<\frac{n-sm}{m-1}$, $\Cc(\beta)=0$ for
	$\beta=\frac{n-sm}{m-1}$, and $\Cc(\beta)<0$ for
	$\frac{n-sm}{m-1}<\beta<\frac{n}{m-1}$.
\end{lemma}

\begin{proof}
It suffices to compute at $e$. Invert the part $|y|<1$ by
$y=z/|z|^2$. The kernel and Jacobian give $|z|^{sm-n}K(z)$.
For the power the nonlinear difference becomes
$-|z|^{(m-1)\beta}(1-|z|^{-\beta})^{m-1}$, and for the logarithm it becomes
$-(\log|z|)^{m-1}$. The cutoff $|e-y|>\eps$ becomes $|e-z|>\eps|z|$.
The two cutoffs differ only in the shell
$\eps<|e-z|\le\eps/(1-\eps)$. Its volume is $O(\eps^{n+1})$,
and the unpaired integrand there is $O(\eps^{m-1-n-sm})$.
The resulting error is therefore $O(\eps^{m-sm})$.
The combined numerator is $O(|e-z|^m)$ near $e$.
At infinity integrability follows from $(m-1)\beta<n$ for
the power and from $n,sm>0$ for the logarithm. This proves
\eqref{eq:powerlaw} by scaling and invariance under addition of
constants. The signs follow from \eqref{eq:C}.

For the comparison at equality we need a strict inequality while
leaving the gradient unchanged at large distances. We obtain it
by modifying the logarithm only in $B_2$.
Write $w=-\log|x|$. Extend its restriction to $B_2^c$ smoothly
inside $B_2$ and add a nonnegative smooth function supported there
with sufficiently large integral to obtain
$\int_{B_2}(\psi-w)\,dy>0$. For $r=|x|$ large and $\mathcal T=\log r$,
\[
 (-\Delta_m)^s\psi(x)-(-\Delta_m)^s w(x)
 =\kappa\int_{B_2}
 \frac{(\mathcal T+w(y))^{m-1}-(\mathcal T+\psi(y))^{m-1}}{|x-y|^{n+sm}}\,dy.
\]
Both bases are at least $\mathcal T/2$. After multiplication by $\mathcal T^{2-m}$
the numerator is bounded in absolute value by
$C(1+|w(y)|)^{\max\{1,m-1\}}$ by the mean value theorem.
Since $r/|x-y|\to1$ uniformly on $B_2$, dominated convergence gives
\[
 \lim_{r\to\infty}r^{n+sm}\mathcal T^{2-m}
  ((-\Delta_m)^s\psi(x)-(-\Delta_m)^s w(x))
 =-\kappa(m-1)\int_{B_2}(\psi-w)\,dy<0. \qedhere
\]
\end{proof}

\smallskip
\noindent\textit{Fourier normalization for $m=2$.}\enspace
For $\kappa=4^s s\,\Gamma(n/2+s)/(\pi^{n/2}\Gamma(1-s))$, the Fourier
symbol is $|\xi|^{2s}$ with kernel $e^{-ix\cdot\xi}$.
For $0<b<n-2s$, we use the Riesz kernel formula
\cite[Chapter~V]{Stein} to compute
$\mathcal F^{-1}(|\xi|^{2s}\mathcal F(|x|^{-b}))$.
Comparison with \eqref{eq:powerlaw} for $x\ne0$ gives
\[
 \Cc(b)=2^{2s}
 \frac{\Gamma((n-b)/2)\Gamma((b+2s)/2)}
      {\Gamma(b/2)\Gamma((n-b-2s)/2)},
 \qquad 0<b<n-2s.
\]
For $s=1/2$, Lemma~\ref{lem:threshold} gives
$\Lambda=\lim_{b\downarrow0}\Cc(b)/b
=\sqrt\pi\,\Gamma(n/2)/\Gamma((n-1)/2)$.
In dimension two, $\kappa=1/(2\pi)$ thus gives $\Lambda=1$,
whereas $\kappa=1$ gives $\Lambda=2\pi$.

\smallskip
The next estimate turns a lower bound on a ball average into a
pointwise lower bound at any distance. In Section~\ref{sec:main},
we vary the ball with the height of the solution. In
Section~\ref{sec:super}, we fix the ball and let the point tend to infinity.

\begin{lemma}\label{lem:barrier}
Let $v\in L^{m-1}_{sm}(\R^n)$ be finite, nonnegative and lower
semicontinuous. Suppose that $(-\Delta_m)^s v\ge0$ in $\R^n$
in the viscosity sense.
If $n\le sm$, then $v$ is constant. If $n>sm$, then for
all $x,y\in\R^n$ and $R>0$,
\begin{equation}\label{eq:fund}
 v(y)\ge c\left(\frac{R}{R+|y-x|}\right)^{\frac{n-sm}{m-1}}
       \left(\avint_{B_R(x)}v^{m-1}\right)^{1/(m-1)}.
\end{equation}
\end{lemma}
\begin{proof}
Suppose first that $n\le sm$. Del Pezzo and Quaas \cite[Theorem~1.2 and Remark~1.3]{DQ}
proved constancy for nonnegative lower semicontinuous weak supersolutions
and discussed the viscosity case. We give a direct proof using the
strict comparison needed in Section~\ref{sec:rest}.
If $v$ is nonconstant, subtract its infimum so that $v>0$ and
$\inf v=0$. Now $\Lambda\le0$, whence $(-\Delta_m)^s\psi<0$ outside
$\overline B_{R_0}$ for some $R_0>2$. Choose
$0<c<\tfrac12\min_{\overline B_{R_0}}v$. For $T$ large,
$w_T=c(1+\psi/T)$ is below $v$ on this ball and tends to $-\infty$
at infinity. A negative minimum of $v-w_T$ would give, by vertical
translation, a global lower test outside the ball with nonzero
gradient and strictly negative operator. Hence $v\ge w_T$.
Letting $T\to\infty$ gives $v\ge c$, a contradiction.

Suppose now that $n>sm$ and $v\not\equiv0$, so $v>0$.
By translation and scaling it suffices to prove \eqref{eq:fund}
for $x=0$, $R=1$. Write $\Phi(y)=|y|^{-\frac{n-sm}{m-1}}$ and choose a smooth
positive bounded $\Psi$ equal to $\Phi$ outside $B_2$ with
$\int_{B_2}(\Psi^{m-1}-\Phi^{m-1})\,dz>0$.
Indeed, $\Phi^{m-1}$ is locally integrable, so adding a sufficiently
large nonnegative smooth bump inside $B_2$ to a positive smooth
extension suffices. Since $(-\Delta_m)^s\Phi=0$ off the origin,
we may subtract the two integrals. For $|y|>4$, the difference
of their integrands, multiplied by $|y|^{n+sm}$, is supported in
$B_2$ and bounded in absolute value by $C(1+\Phi^{m-1})$ on $B_2$.
Dominated convergence gives
\[
 \lim_{|y|\to\infty}|y|^{n+sm}(-\Delta_m)^s\Psi(y)
 =-\kappa\int_{B_2}(\Psi^{m-1}-\Phi^{m-1})\,dz<0 .
\]
Fix $R_0>2$ so that $(-\Delta_m)^s\Psi<0$ outside $\overline B_{R_0}$.
For $|y|\le R_0$ we have $B_1\subset B_{R_0+1}(y)$. Applying
\eqref{eq:bridge} on the larger ball and using the boundedness of
$\Psi$, we obtain
\[
 v(y)\ge c\left(\avint_{B_1}v^{m-1}\right)^{1/(m-1)}\Psi(y).
\]
If this inequality fails outside the ball, the difference attains
a negative minimum there because $v\ge0$ and $\Psi\to0$ at infinity.
At that point a vertical translate of the right-hand side touches
$v$ from below globally. Its gradient is nonzero since $\Psi=\Phi$
there, and its fractional $m$-Laplacian is strictly negative,
a contradiction.
Use $\Psi(y)\ge c(1+|y|)^{-\frac{n-sm}{m-1}}$ to conclude.
\end{proof}

\section{Proofs of Theorems~\ref{thm:main} and~\ref{thm:general}}\label{sec:main}

We prove Theorem~\ref{thm:general} first and then take $f(t)=t^p$.
For unbounded solutions, we use a variant of the doubling lemma of
Pol\'a\v{c}ik, Quittner and Souplet \cite[Lemma~5.1]{PQS} that
controls the distance traveled even as the allowed relative
increase in $u$ tends to zero.

\begin{lemma}\label{lem:select}
Let $u$ be positive and continuous on $\R^n$. Fix $h,H>0$,
$L>1$ and $0<\eps\le1$. Suppose $\rho$ is continuous on $[1,\infty)$
and $0<\rho(A)\le A^{-h}$ for all $A\ge1$. Then for every $x_0$
with $A_0=u(x_0)\ge1$, there is a point $x$ with $A=u(x)\ge A_0$ such that
\[
 |x-x_0|\le C_{h,L}\eps^{-1}HA_0^{-h},\qquad
 \sup_{B_{LH\rho(A)}(x)}u\le(1+\eps A^h\rho(A))A .
\]
\end{lemma}
\begin{proof}
If the second inequality fails at height $A$, set
$z=\eps A^h\rho(A)\le1$ and move at most $LH\rho(A)$ to a point
of height $A'>(1+z)A$. Since $1-(1+z)^{-h}\ge h2^{-h-1}z$,
\[
 A^{-h}-(A')^{-h}\ge A^{-h}\big(1-(1+z)^{-h}\big)
 \ge c_h\eps\rho(A).
\]
Summing over successive steps gives the stated distance bound.
An infinite sequence would lie in a compact ball, so its heights
would be bounded.
Then $A^h\rho(A)$ would be bounded away from zero, forcing the
heights to grow at least geometrically, a contradiction.
\end{proof}

\begin{proof}[Proof of Theorem~\ref{thm:general}]
\pdfbookmark[2]{Proof of Theorem \getrefnumber{thm:general}}{proof.general}%
Every bounded continuous function belongs to $L^{m-1}_{sm}(\R^n)$.
Let $u\in C(\R^n)\cap L^{m-1}_{sm}(\R^n)$ be a positive viscosity solution of
\eqref{eq:general}. If $n\le sm$, Lemma~\ref{lem:barrier} applies
since $(-\Delta_m)^s u\ge0$. Assume $n>sm$. We use the growth condition
\eqref{eq:coef} only to rule out unbounded solutions.

\smallskip
\noindent\textbf{Step 1.} Suppose that $u$ is bounded and nonconstant. Set
\[
 u_*=\inf_{\R^n}u,\qquad v=u-u_*,\qquad S_0=\sup_{\R^n}v>0.
\]
By the strong minimum principle, $v>0$. Since $\inf v=0$,
$V_x(t)\to0$ as $t\to\infty$ for each fixed $x$.
We claim that for every $R\ge1$ there is a point $x$ such that
\[
 A=v(x)\ge S_0/2,\qquad V_x(T)\ge c_0A,\qquad T=R/A^{1/\ell}.
\]
Indeed, the function $W(z)=v(x+Rz)/A$ satisfies
\[
 (-\Delta_m)^s W=R^{sm-q}A^{q-m+1}f(u_*+AW)|DW|^q .
\]
For $S_0/2\le A\le S_0$ and $1\le W\le2$, the argument of $f$
lies in $[u_*+S_0/2,u_*+2S_0]$. Thus the coefficient is bounded
above by $CR^{sm-q}$, uniformly in $x$ and $R$.
With the constants of Lemma~\ref{lem:upper}, first choose
$0<\delta_R\le\min\{1/2,\delta_*\}$ so that
$CR^{sm-q}\delta_R^q\le\gamma_0$, and then choose $x=x_R$
with $A=v(x)>S_0/(1+\delta_R)$. Thus $W\le1+\delta_R$ everywhere
and Lemma~\ref{lem:upper} proves the claim.

If $q\ge sm$, the choices of $\delta_R$ and $x_R$ for $R=1$
work for every $R\ge1$. Keeping $x$ fixed and letting $R\to\infty$
contradicts $V_x(t)\to0$.

If $q<sm$, the point $x$ may depend on $R$. We estimate how much
$V_x$ can decrease after the scale $T$. Let $T'>T$ be the first
time at which $V_x(T')=c_0A/2$. On $[T,T']$ we have
$c_0 S_0/4\le V_x(t)\le S_0$. Thus by \eqref{eq:height},
$c_1c_0S_0/4\le v(y)\le S_0$ at every minimizer. In particular,
$f(u_*+v(y))$ has a positive lower bound independent of $R$.
Integrating \eqref{eq:scalar} with coefficient $f(u_*+\cdot)$ gives
\[
 \log2\le\log\frac{V_x(T)}{V_x(T')}
 \le C\int_T^{T'} t^{-\chi(sm-q)/q}\frac{dt}{t}
 \le C R^{-\chi(sm-q)/q}.
\]
Letting $R\to\infty$ gives a contradiction.

\medskip
\noindent\textbf{Step 2.} Suppose that $u$ is unbounded and that
\eqref{eq:coef} holds with exponent $\theta$. We now take $v=u$
in \eqref{eq:inf} and fix $L,\delta_*,\gamma_0,c_0$ as in
Lemma~\ref{lem:upper}. We seek a point $x$ of large height
$A=u(x)$ and a radius $R$ such that
\[
 V_x(T)\ge c_0A,\qquad T=R/A^{1/\ell}.
\]
The competitor $y=0$ will force $V_x$ below $c_0A/2$ at a later
scale. We must choose $R$ so that \eqref{eq:scalar} precludes
such a decrease between the two scales.

Fix $x$ and $R$ and set $W(z)=u(x+Rz)/A$. The rescaled equation is
\[
 (-\Delta_m)^s W=R^{sm-q}A^{q-m+1}f(AW)|DW|^q.
\]
To apply Lemma~\ref{lem:upper} with $\delta\le1$, we need an upper
bound for the coefficient only where $1\le W\le2$. We use
\[
 B=B(A,R):=R^{sm-q}A^{q-m+1}\max_{A\le\zeta\le2A}f(\zeta).
\]

For the lower contact, suppose $V_x(t)\ge c_0A/2$.
Then \eqref{eq:height} gives
\[
 \frac{c_1c_0}{2}A\le u(y)\le V_x(t)\le A
\]
for every minimizer $y$. Fix $\lambda=4/(c_1c_0)$. If
$A\ge2/(c_1c_0)$ and $\zeta\in[A,2A]$, then
$1\le u(y)\le\zeta\le\lambda u(y)$. By \eqref{eq:coef} and
$\theta\ge0$,
\[
 \max_{A\le\zeta\le2A}f(\zeta)\le C_\lambda A^\theta f(u(y)).
\]
Since $V_x(t)/A\in[c_0/2,1]$ and $tA^{1/\ell}=R(t/T)$,
we obtain from \eqref{eq:scalar}
\begin{equation}\label{eq:relative}
 -\frac{tV_x'(t)}{V_x(t)}
 \le C A^{\chi\theta/q}B^{-\chi/q}
      (t/T)^{\chi(q-sm)/q}
 \quad\text{for a.e. such }t .
\end{equation}
Here $C$ may also depend on $\theta$ and $C_\lambda$,
but is independent of $x,R,A$ and of the initial point $x_0$
chosen below.

The upper test requires $B\delta^q$ to be small, but
\eqref{eq:relative} contains $B^{-\chi/q}$. We shall arrange
that $B\delta^q=\eps^q$ at the selected point, so that
$B^{-\chi/q}=(\delta/\eps)^\chi$. Fix $0<\eps\le\min\{1,\delta_*,\gamma_0^{1/q}\}$. To allow for
the factor $A^{\chi\theta/q}$ in \eqref{eq:relative}, choose $h>0$
so that
\begin{equation}\label{eq:hhat}
 \widehat h=h+\theta/q<\frac{m-1}{n-sm}\min\{1,sm/q\} .
\end{equation}
This is possible precisely because $\theta<\frac{m-1}{n-sm}\min\{q,sm\}$.
Take $x_0$ with $A_0=u(x_0)$ arbitrarily large and keep
$H=1+|x_0|$ fixed throughout the selection. For each $A\ge1$
write $R=H\rho$ and allow a relative increase $\delta=\eps A^h\rho$.
Then $B(A,R)=B(A,H)\rho^{sm-q}$.
There are two constraints on $\rho$. Lemma~\ref{lem:select} requires
$\rho\le A^{-h}$ to control the distance traveled. To apply
Lemma~\ref{lem:upper} it suffices to have
\[
 B\delta^q=\eps^q B(A,H)A^{hq}\rho^{sm}
 \le\eps^q .
\]
Thus decreasing $\rho$ decreases $B\delta^q$ even when $q>sm$.
We take the largest radius allowed by these two constraints,
\begin{equation}\label{eq:rho}
 \rho(A)=\min\left\{A^{-h},
      \big(B(A,H)A^{hq}\big)^{-1/(sm)}\right\},
 \qquad R=H\rho(A),\qquad \delta=\eps A^h\rho(A).
\end{equation}
Then $\delta\le\eps$ and $B\delta^q\le\eps^q\le\gamma_0$.
It remains to show that the second term in \eqref{eq:rho}
realizes the minimum at the selected point.

Since $\max_{A\le\zeta\le2A} f(\zeta)=\max_{1\le r\le2} f(Ar)$,
continuity of $f$ and compactness of $[1,2]$ imply that $B(A,H)$
and hence $\rho(A)$ depend continuously on $A$. Apply Lemma~\ref{lem:select}
to obtain $x$ with $A=u(x)\ge A_0$ and use \eqref{eq:rho} at this
point. Write $\rho=\rho(A)$. For $A_0$ large, the distance
bound gives $|x-x_0|\le H$, so $|x|\le2H$. The same lemma gives
$\sup_{B_L}W\le1+\delta$. By our choice of $\rho$ we can apply
Lemma~\ref{lem:upper} to obtain
\[
 \avint_{B_R(x)} u^{m-1}\ge c A^{m-1},\qquad V_x(T)\ge c_0A.
\]
We use the first estimate to bound $\rho$ and the second to start
the integration of \eqref{eq:relative}. Indeed, applying
\eqref{eq:fund} to $u$ with the ball $B_R(x)$ and $y=0$ gives
\[
 u(0)\ge c A\left(\frac{R}{R+|x|}\right)^{\frac{n-sm}{m-1}}
 \ge c A(\rho/3)^{\frac{n-sm}{m-1}},
 \qquad \rho\le C_u A^{-\frac{m-1}{n-sm}}<A^{-h}.
\]
Here $C_u$ depends on $u(0)$ but is independent of $x_0$ and
$H$. The strict inequality holds for large $A_0$ since $h<\frac{m-1}{n-sm}$.
Thus the second term realizes the minimum in \eqref{eq:rho},
so $B\delta^q=\eps^q$ and
\begin{equation}\label{eq:B}
 B=(A^h\rho)^{-q}.
\end{equation}

Choose $J_0>1$ such that $(2/J_0)^\ell<c_0/4$.
Since $|x|\le2H$, the competitor $y=0$ in \eqref{eq:inf} gives
\[
 V_x(J_0H/A^{1/\ell})\le u(0)+(2/J_0)^\ell A<c_0 A/2
\]
when $A_0$ is large. By continuity there is a first $T'>T$
with $V_x(T')=c_0A/2$, and $T'/T\le J_0/\rho$.
On $[T,T']$ we have $c_0A/2\le V_x(t)\le A$, so we may integrate
\eqref{eq:relative} since $V_x$ is locally Lipschitz. Substituting
\eqref{eq:B} gives $A^{\chi\theta/q}B^{-\chi/q}
=A^{\chi\widehat h}\rho^\chi$. Integrating with respect to
$dt/t$ and setting $\tau=t/T$, we obtain
\[
 \log2\le\log\frac{V_x(T)}{V_x(T')}
 \le C A^{\chi\widehat h}\rho^\chi
   \int_1^{J_0/\rho}\tau^{\chi(q-sm)/q}\frac{d\tau}{\tau}.
\]
A single power bound suffices for all $q>0$.
By \eqref{eq:hhat}, choose
$\frac{n-sm}{m-1}\widehat h<\lambda_*<\min\{1,sm/q\}$.
For $\tau\ge1$, we have
$\tau^{\chi(q-sm)/q}\le\tau^{\chi(1-\lambda_*)}$.
Since $\lambda_*<1$, the integral is at most
$C\rho^{-\chi(1-\lambda_*)}$. Using $\rho\le C_u A^{-\frac{m-1}{n-sm}}$,
we conclude that
\[
 \log2\le C A^{\chi\widehat h}\rho^{\chi\lambda_*}
 \le C_u A^{-\chi(\frac{(m-1)\lambda_*}{n-sm}-\widehat h)}\longrightarrow0,
 \qquad A\ge A_0\to\infty.
\]
This contradiction completes the proof.
\end{proof}

\begin{proof}[Proof of Theorem~\ref{thm:main}]
\pdfbookmark[2]{Proof of Theorem \getrefnumber{thm:main}}{proof.main}%
For every $p\in\R$, the function $f(t)=t^p$ satisfies
\eqref{eq:coef} with $\theta=0$ and $C_\lambda=\max\{1,\lambda^p\}$.
Hence Theorem~\ref{thm:general} gives constancy for positive solutions
of \eqref{eq:problem}. If $p\ge0$, the strong minimum principle in
Section~\ref{sec:contacts} shows that every nonnegative solution is
either identically zero or strictly positive. The conclusion follows.
\end{proof}

\section{Proof of Theorem~\ref{thm:super}}\label{sec:super}

Throughout this section we assume $n>sm$, $p\in\R$, $q>0$ and
$M>0$. For $0<q<sm$ and infimum zero, we obtain two-sided bounds
for the minimum of a positive supersolution on large balls. At the
critical exponent these bounds have the same order, so a further
comparison with the fundamental solution is needed.

For $p\ge0$, subtracting the infimum from a nonconstant positive
supersolution preserves \eqref{eq:supersol}.
For $p<0$, subtracting a positive infimum increases the coefficient
on the right. The following truncation reduces the necessity argument
to the case $p=0$ and will also be used for $q=sm$.

Suppose $u$ is a nonconstant positive viscosity supersolution of
$(-\Delta_m)^s u=Mf(u)|Du|^q$, where $f$ is continuous and positive on
$(0,\infty)$. Write $u_*=\inf u$. By the strong minimum principle
in Section~\ref{sec:contacts}, we have $u>u_*$ in $\R^n$. For $h>0$, set
\begin{equation}\label{eq:cut}
 w_h=\min\{u-u_*,h\},\qquad
 \mu_h=M\inf_{0<t\le h}f(u_*+t).
\end{equation}
Then $w_h$ is positive and lower semicontinuous, has infimum zero and satisfies
$(-\Delta_m)^s w_h\ge\mu_h|Dw_h|^q$.
Indeed, let $\phi$ touch $w_h$ from below at $x$ in $B_\rho(x)$.
If $w_h(x)<h$, then $\phi+u_*$ touches $u$ from below at $x$
in the same ball. Since $w_h\le u-u_*$ everywhere with equality
at $x$, truncating the exterior values can only increase the
operator. Moreover, $Mf(u(x))\ge\mu_h$.
If $w_h(x)=h$, then $\phi$ has a local maximum at $x$,
so $D\phi(x)=0$ and both integrals defining
$(-\Delta_m)^s[\phi,w_h](x,\rho)$ are nonnegative. In particular, if
$f(t)=t^p$ with $p<0$, then $\mu_h=M(u_*+h)^p>0$ for every $h>0$.

Truncating a singular power from above lowers its values inside
a ball and increases its fractional $m$-Laplacian outside the ball.
The following construction applies to every $q>0$.

\begin{lemma}\label{lem:cap}
Let $p\in\R$, $q>0$, $0<\beta<\frac{n-sm}{m-1}$ and $A,R>0$. Set
\[
 U(x)=A\max\{1,|x|/R\}^{-\beta},\qquad x\in\R^n.
\]
If
\begin{equation}\label{eq:capcondition}
 (p+q-m+1)\beta+q-sm\ge0,\quad
 M\le\frac{\Cc(\beta)}{\beta^q}A^{m-1-p-q}R^{q-sm},
\end{equation}
then $U$ satisfies \eqref{eq:supersol} in the viscosity sense.
\end{lemma}
\begin{proof}
Suppose $\phi$ touches $U$ from below at $x$ in $B_\rho(x)$.
If $|x|\le R$, then $\phi\le U\le A=\phi(x)$ in $B_\rho(x)$.
Thus $D\phi(x)=0$. Since $U\le A$ everywhere, both integrals
defining $(-\Delta_m)^s[\phi,U](x,\rho)$ are nonnegative.

If $|x|>R$, then $U$ is smooth near $x$, so $D\phi(x)=DU(x)\ne0$.
Set $W(y)=AR^\beta|y|^{-\beta}$ for $y\ne0$.
Since $U(x)=W(x)$ and $U(y)\le W(y)$ for all $y\ne0$,
the monotonicity of $J$ gives
\[
(-\Delta_m)^s U(x)\ge(-\Delta_m)^s W(x).
\]
By \eqref{eq:powerlaw} and
$|DU(x)|=\beta AR^\beta|x|^{-\beta-1}$, we obtain
\begin{equation}\label{eq:ratio}
	\frac{(-\Delta_m)^s U(x)}{U(x)^p|DU(x)|^q}
	\ge\frac{\Cc(\beta)}{\beta^q}A^{m-1-p-q}R^{q-sm}
	\left(\frac{|x|}{R}\right)^{(p+q-m+1)\beta+q-sm},
	\qquad |x|>R .
\end{equation}
Since $|x|>R$, the right-hand side of \eqref{eq:ratio}
is at least $M$ by \eqref{eq:capcondition}.
Using again the monotonicity of $J$, we conclude that
\[
(-\Delta_m)^s[\phi,U](x,\rho)
\ge(-\Delta_m)^s U(x)
\ge MU(x)^p|D\phi(x)|^q.
\]
This completes the proof.
\end{proof}

For $0<q<sm$, we estimate $\min_{\overline B_R}v$ for all
sufficiently large $R$. Lemma~\ref{lem:barrier} gives the lower
bound. For the upper bound, we integrate the differential inequality
\eqref{eq:scalar} of Lemma~\ref{lem:lower}.

\begin{lemma}\label{lem:decay}
Let $p\in\R$ and $0<q<sm$. Suppose $v\in L^{m-1}_{sm}(\R^n)$ is finite,
positive and lower semicontinuous, satisfies \eqref{eq:supersol}
in the viscosity sense and has infimum zero.
Then $p+q>m-1$ and, with $\alpha=\frac{sm-q}{p+q-m+1}$,
\begin{equation}\label{eq:both}
 c(1+R)^{-\frac{n-sm}{m-1}}\le\min_{\overline B_R}v\le C R^{-\alpha}
 \quad\text{for all sufficiently large }R.
\end{equation}
The constants and the lower bound on $R$ may depend on
$n,m,s,\kappa,p,q,M$ and $v$.
\end{lemma}
\begin{proof}
Applying \eqref{eq:fund} with $x=0$ and $R=1$, we obtain
\[
v(y)\ge c(1+|y|)^{-\frac{n-sm}{m-1}}
\quad\text{for all }y\in\R^n,
\]
since $\avint_{B_1}v^{m-1}>0$.
Taking the minimum over $\overline B_R$ gives the lower bound.

For the upper bound, recall that $V_0$ is continuous and nonincreasing,
with limits $v(0)>0$ as $t\downarrow0$ and $\inf v=0$ as $t\to\infty$.
For every sufficiently small $A>0$, choose $0<t_1<t_2$ such that
$V_0(t_1)=2A$ and $V_0(t_2)=A$. For $t\in[t_1,t_2]$, let $y$ be a minimizer
in \eqref{eq:inf} with $x=0$. By \eqref{eq:height},
\[
c_1A\le c_1V_0(t)\le v(y)\le V_0(t)\le2A.
\]
Thus $v(y)^p$ is comparable to $A^p$
for either sign of $p$.
Applying \eqref{eq:scalar} with $f(t)=Mt^p$ and
integrating over $[t_1,t_2]$, we obtain
\begin{align*}
 \log2
 &\le C A^{-\chi(p+q-m+1)/q}
 \int_{t_1}^{t_2}(t A^{1/\ell})^{-\chi(sm-q)/q}\frac{dt}{t}\\
 &\le C A^{-\chi(p+q-m+1)/q}(t_1 A^{1/\ell})^{-\chi(sm-q)/q}.
\end{align*}
Since $0<q<sm$, it follows that $t_1A^{1/\ell}\le CA^{\frac{m-1-p-q}{sm-q}}$. A minimizer at $t_1$ therefore satisfies
\[
 v(y)\le2A,\qquad |y|\le t_1(2A)^{1/\ell}\le C A^{\frac{m-1-p-q}{sm-q}} .
\]
If $p+q\le m-1$, these points stay in a fixed closed ball as $A\downarrow0$.
This is impossible, since $v$ has a positive minimum on that ball.
Thus $p+q>m-1$. For $R$ large, take $A=(2C/R)^\alpha$ with $C$ as in
the bound for $|y|$. Then $|y|\le R/2$ and $v(y)\le2A$, as required.
\end{proof}

\begin{proof}[Proof of Theorem~\ref{thm:super}]
\pdfbookmark[2]{Proof of Theorem \getrefnumber{thm:super}}{proof.super}%
We first prove that a nonconstant positive supersolution with
infimum zero exists if and only if $S(p,q)>n(m-1)$. We then remove
the restriction on the infimum.

\smallskip
\noindent\textbf{Step 1.} Let $v$ be a positive supersolution with
$\inf v=0$. By Lemma~\ref{lem:decay}, $p+q>m-1$. Comparing the
two bounds in \eqref{eq:both} gives
\[
 R^{\alpha-\frac{n-sm}{m-1}}\le C,\qquad
 \alpha=\frac{sm-q}{p+q-m+1},
\]
for all sufficiently large $R$. Hence $\alpha\le\frac{n-sm}{m-1}$,
or equivalently $S(p,q)\ge n(m-1)$ by \eqref{eq:crit}.

\medskip
\noindent\textbf{Step 2.} Suppose that $S(p,q)=n(m-1)$. Then $\alpha=\frac{n-sm}{m-1}$.
The bounds in \eqref{eq:both} now have the same order.
We use them to compare a rescaling of $v$ with a positive
multiple of $\Phi(z)=|z|^{-\alpha}$, which satisfies
$(-\Delta_m)^s\Phi=0$ and $D\Phi\ne0$ in $\R^n\setminus\{0\}$.
By \eqref{eq:both},
\[
 0<\mu_0:=\liminf_{|x|\to\infty}|x|^\alpha v(x)<\infty .
\]
Indeed, if $x_R$ minimizes $v$ on $\overline B_R$, then
$v(x_R)\to0$. Positivity and lower semicontinuity imply
$|x_R|\to\infty$, and $|x_R|^\alpha v(x_R)\le R^\alpha v(x_R)\le C$.
The lower bound follows from \eqref{eq:fund} with $x=0$ and $R=1$.

Choose $R_j\to\infty$ and unit vectors $e_j$ realizing the liminf.
After passing to a subsequence, we may assume $e_j\to e$. Set
\[
 v_j(z)=R_j^\alpha v(R_jz),\qquad v_j(e_j)\to\mu_0 .
\]
By \eqref{eq:crit}, the functions $v_j$ satisfy
the same inequality with the same $M$. For every sequence
$w_j\to w\ne0$,
\begin{equation}\label{eq:liminf}
 \liminf_j v_j(w_j)\ge\mu_0\Phi(w),
\end{equation}
since $v_j(w_j)=|w_j|^{-\alpha}(|R_jw_j|^\alpha v(R_jw_j))$ and
$R_j|w_j|\to\infty$. We use \eqref{eq:liminf} first to locate the
contact and then to estimate the exterior integral.

Set $\phi(z)=\mu_0\Phi(z)-|z-e|^2$ and minimize $v_j-\phi$ on
$\overline B_{1/4}(e)$. Denote the minimum by $c_j$ and a minimizing
point by $z_j$. The competitor $e_j$ gives $\limsup c_j\le0$.
If a subsequence of $z_j$ tends to $z_*$, then \eqref{eq:liminf}
gives $\liminf c_j\ge |z_*-e|^2$ along that subsequence. Hence
\[
 z_j\to e,\quad c_j\to0,\quad v_j(z_j)\to\mu_0,\qquad
 D\phi(z_j)\to-\mu_0\alpha e .
\]
Fix $0<\rho\le1/8$.
For large $j$ we have $B_\rho(z_j)\subset B_{1/4}(e)$, and
$\phi+c_j$ touches $v_j$ from below in $B_\rho(z_j)$.

The tests $\phi+c_j$ have uniformly bounded $C^2$ norms on
$\overline B_{1/4}(e)$, and $|D\phi(z_j)|$ stays bounded away from
zero. The viscosity inequality and Lemma~\ref{lem:pv} give
\[
 Mv_j(z_j)^p|D\phi(z_j)|^q
 \le C\rho^{m-sm}+\int_{|h|\ge\rho}G_j(h)\,dh,\qquad
 G_j(h)=\frac{\kappa J\big(v_j(z_j)-v_j(z_j+h)\big)}{|h|^{n+sm}},
\]
where $C$ is independent of $j$ and $\rho$.
For $|h|\ge\rho$ with $h\ne-e$, we have $z_j+h\to e+h\ne0$.
Since $v_j(z_j+h)$ enters the argument of $J$ with a minus sign,
\eqref{eq:liminf} and the monotonicity of $J$ give
\[
 \limsup_j G_j(h)\le\frac{\kappa}{|h|^{n+sm}}
 J\big(\mu_0-\mu_0\Phi(e+h)\big).
\]
The singularity on the right at $-e$ is integrable since
$\alpha(m-1)=n-sm<n$. To pass this upper bound through the integral,
observe that $v_j\ge0$ and $v_j(z_j)\to\mu_0$. Hence for large $j$,
\[
 G_j(h)\le \kappa(2\mu_0)^{m-1}|h|^{-n-sm},\qquad |h|\ge\rho.
\]
The right-hand side is integrable on this exterior region.
Applying Fatou's lemma to the difference between this bound and
$G_j$ yields
\[
 \limsup_j\int_{|h|\ge\rho}G_j(h)\,dh
 \le\int_{|h|\ge\rho}\limsup_jG_j(h)\,dh.
\]
Combining this with the local estimate gives
\[
 0<M\mu_0^p(\mu_0\alpha)^q
 \le C\rho^{m-sm}
 +\kappa\mu_0^{m-1}\int_{|h|\ge\rho}
 \frac{J(1-\Phi(e+h))}{|h|^{n+sm}}\,dh .
\]
We now let $\rho\downarrow0$. Since $m>sm$, the local error
tends to zero and the remaining term tends to
$\mu_0^{m-1}(-\Delta_m)^s\Phi(e)=\mu_0^{m-1}\Cc(\alpha)=0$. This contradicts the
strict positivity of the left-hand side.

\medskip
\noindent\textbf{Step 3.} Conversely, suppose that $S(p,q)>n(m-1)$.
Then \eqref{eq:crit} gives $p+q>m-1$ and $0<\alpha=\frac{sm-q}{p+q-m+1}<\frac{n-sm}{m-1}$.
Take $\beta=\alpha$ and $A=1$ in Lemma~\ref{lem:cap}.
The exponent $(p+q-m+1)\beta+q-sm$ is zero. Since $q<sm$,
we can choose $R$ so small that
$M\le\Cc(\alpha)\alpha^{-q}R^{q-sm}$.
The resulting supersolution is bounded, positive and continuous,
and tends to zero at infinity. This proves the criterion for infimum zero.

\medskip
\noindent\textbf{Step 4.} We now drop the restriction on the infimum.
Suppose first that $p\ge0$. If $u$ is a nonconstant positive
supersolution, then $v=u-\inf u$ is positive by the strong minimum
principle and satisfies \eqref{eq:supersol} since $u^p\ge v^p$.
Thus $S(p,q)>n(m-1)$ by Steps~1 and~2. Conversely, Step~3 gives
existence whenever $S(p,q)>n(m-1)$.

Suppose now that $p<0$. Given a nonconstant positive supersolution
$u$, set $u_*=\inf u$ and apply \eqref{eq:cut} with $f(t)=t^p$.
Since $\mu_h=M(u_*+h)^p>0$ and $\inf w_h=0$, Steps~1 and~2
applied to $w_h$ with $p=0$ and coefficient $\mu_h$ give $S(0,q)>n(m-1)$.

It remains to prove existence for $p<0$ when $S(0,q)>n(m-1)$.
Fix $u_*>0$. By Step~3 with $p=0$, there is a bounded positive
continuous function $v$ with infimum zero satisfying
$(-\Delta_m)^s v\ge Mu_*^p|Dv|^q$. Then $u=u_*+v$ satisfies
\eqref{eq:supersol}, since $u^p\le u_*^p$.
Thus a nonconstant positive supersolution exists if and only if
$S(p_+,q)>n(m-1)$. Equivalently, every positive supersolution is
constant precisely when \eqref{eq:serrin} holds.
\end{proof}

\section{Proof of Theorem~\ref{thm:rest}}\label{sec:rest}

We continue to assume $n>sm$. For $q>sm$, increasing $R$
in \eqref{eq:capcondition} allows arbitrarily large $M$ once
$\beta$ is sufficiently small. For $q=sm$, the conditions
are independent of $R$ and reduce to
\[
p+q\ge m-1,\qquad
M\le\frac{\Cc(\beta)}{\beta^{sm}}A^{m-1-p-q}.
\]
If $p+q>m-1$, the latter inequality holds for any given
$M>0$ provided that $A$ is sufficiently small.
If $p+q=m-1$, the condition reduces to
\[
M\le\frac{\Cc(\beta)}{\beta^{sm}}.
\]
If $p+q<m-1$, the first condition fails for every $\beta>0$.
To analyze the threshold at $p+q=m-1$, we use the identity
$\Cc(b)/b^{sm}=b^{m-1-sm}\Cc(b)/b^{m-1}$.

\begin{lemma}\label{lem:threshold}
The function $b\mapsto\Cc(b)/b^{m-1}$ is strictly decreasing on $\left(0,\frac{n-sm}{m-1}\right)$,
with limits $\Lambda$ at zero and $0$ at $\frac{n-sm}{m-1}$. If $sm<m-1$, then
$\Cc(b)/b^{sm}$ attains a positive maximum in $\left(0,\frac{n-sm}{m-1}\right)$.
\end{lemma}
\begin{proof}
	By \eqref{eq:C},
	\[
	\frac{\Cc(b)}{b^{m-1}}=\int_{|z|>1}
	\left(\frac{1-e^{-b\log|z|}}b\right)^{m-1}
	(1-|z|^{(m-1)b+sm-n})K(z)\,dz .
	\]
	For each $|z|>1$, we have $\frac{1-e^{-b\log|z|}}b
	=\int_0^{\log|z|}e^{-bt}\,dt\le\log|z|$.
The integral in $t$ is strictly decreasing in $b$, as is
$1-|z|^{(m-1)b+sm-n}$. Both factors are positive. Moreover,
	\[
	0<1-|z|^{(m-1)b+sm-n}\le1-|z|^{sm-n}.
	\]
	Thus the integrand is dominated by the integrable function
	in \eqref{eq:Lambda}. The continuity and the stated limits
	follow from the dominated convergence theorem. If $sm<m-1$, then
	\[
	\frac{\Cc(b)}{b^{sm}}
	=b^{m-1-sm}\frac{\Cc(b)}{b^{m-1}}
	\]
	tends to zero at both endpoints. Since this quotient is
	continuous and strictly positive in
	$\left(0,\frac{n-sm}{m-1}\right)$, it attains a positive
	maximum in this interval.
\end{proof}

To prove necessity in Theorem~\ref{thm:rest}(iii), we seek
a global lower test for the supersolution. For
$0<b<\frac{n-sm}{m-1}$, the power $|x|^{-b}$ is singular
at the origin and decays more slowly than the lower bound
in \eqref{eq:fund}. We therefore introduce a bounded radial
function with decay exponent $\nu>\frac{n-sm}{m-1}$
to ensure the existence of a global contact point.
The next lemma estimates its fractional $m$-Laplacian
by comparison with that of a power having the same
logarithmic slope at the contact point.
\begin{samepage}
\begin{lemma}\label{lem:slow}
Let $0<\nu<n/(m-1)$ and define, for $R>0$ and $\eps>0$,
\begin{equation}\label{eq:profile}
 P_R(x)=\big(1+(|x|/R)^\eps\big)^{-\nu/\eps}.
\end{equation}
Writing $P_R(r)$ for the radial profile, fix a unit vector $e$
and set, for $r>0$,
\[
 b=-\frac{rP_R'(r)}{P_R(r)}
   =\frac{\nu(r/R)^\eps}{1+(r/R)^\eps},\qquad
 Q=\frac{r^{sm}(-\Delta_m)^s P_R(re)}{P_R(r)^{m-1}}.
\]
Then there exist $c,C,\eps_0>0$, depending only on $n,m,s,\kappa,\nu$,
such that for every $r,R>0$ and $0<\eps\le\eps_0$,
\begin{equation}\label{eq:slowerr}
 c\eps b^{m-1}(1-b/\nu)\le Q-\Cc(b)
 \le C\eps b^{m-1}(1-b/\nu).
\end{equation}
\end{lemma}
\end{samepage}

\begin{proof}
Since the logarithmic slope $b$ at the contact point
may be arbitrarily small, we need an error estimate
that remains uniform after division by $b^{sm}$.
The factor $b^{m-1}$ in \eqref{eq:slowerr} ensures
this uniformity when $sm\le m-1$. Set $F(t)=\log P_R(re^t)$. By \eqref{eq:profile},
\[
 -F'(t)=\frac{b e^{\eps t}}{1+(b/\nu)(e^{\eps t}-1)},\qquad
 -F''(t)=\eps b(1-b/\nu)
 \frac{e^{\eps t}}{[1+(b/\nu)(e^{\eps t}-1)]^2}.
\]
Since $0<b/\nu<1$, the expression $1+(b/\nu)(e^{\eps t}-1)$
lies between $1$ and $e^{\eps t}$. Hence the fraction in the
formula for $-F''(t)$ lies between $e^{-\eps|t|}$ and $e^{\eps|t|}$. As $F'(0)=-b$, the tangent line $F(0)-bt$ corresponds to the
power $P_R(r)(\rho/r)^{-b}$ in the radial variable $\rho=re^t$.
Let $H(t)=F(0)-bt-F(t)$ denote the difference between this
tangent line and $F$. Taylor's formula gives
\begin{equation}\label{eq:bend}
 \tfrac12\eps b(1-b/\nu)t^2e^{-\eps|t|}
 \le H(t)\le \tfrac12\eps b(1-b/\nu)t^2e^{\eps|t|}.
\end{equation}
Scaling at $re$ and using \eqref{eq:powerlaw}, we obtain
\[
 Q-\Cc(b)=\PV\int_{\R^n}\big(J(Y)-J(X)\big)K(z)\,dz,
\]
where
\[
 X=1-e^{-bt},\qquad
 Y=1-\frac{P_R(r|z|)}{P_R(r)}=1-e^{-bt-H(t)},\qquad t=\log |z|.
\]
Since $H(t)\ge0$, we have $Y\ge X$. Thus $J(Y)-J(X)\ge0$.

We first consider the upper bound. When $1<m<2$, estimating $J(Y)-J(X)$ by $C|Y-X|^{m-1}$
would give only a factor $\eps^{m-1}$ and a power $|t|^{2(m-1)}$ near
$t=0$. The latter need not be integrable against the kernel near
$e$. We instead compare the arguments by their ratio, keeping
the factor $|X|^{m-1}$ intact. For $t\ne0$, the arguments have the same sign, since $P_R$ is
strictly decreasing. Write $Z=Y/X$. If $t<0$, then $0<Z\le1$.
If $t>0$, the formula for $-F'$ gives $b\le -F'(\tau)\le b e^{\eps t}$
for $0\le\tau\le t$. Integrating, we obtain
\[
 bt\le F(0)-F(t)=bt+H(t)\le bt e^{\eps t}.
\]
Since $(1-e^{-x})/x$ decreases for $x>0$, we obtain
$1\le Z\le e^{\eps t}$. In both cases \eqref{eq:bend} and
$|e^x-1|\ge |x|/(1+|x|)$ give
\[
 |Z-1|=\frac{1-e^{-H(t)}}{|e^{bt}-1|}
 \le C\eps(1-b/\nu)|t|(1+\nu|t|)e^{\eps|t|}.
\]
For $Z\ge0$,
\[
 |Z^{m-1}-1|\le\max\{1,m-1\}\max\{1,Z\}^{(m-2)_+}|Z-1|.
\]
For $1<m<2$ this follows because $Z^{m-1}$ lies between $Z$ and $1$.
Using $|X|\le b|t|\max\{1,|z|^{-\nu}\}$ gives
\begin{align*}
 0\le J(Y)-J(X)
 &=|X|^{m-1}|Z^{m-1}-1|\\
 &\le C\eps b^{m-1}(1-b/\nu)\max\{1,|z|^{-(m-1)\nu}\}
 |t|^{m}(1+\nu|t|)e^{\max\{1,m-1\}\eps |t|}.
\end{align*}
The difference vanishes at $t=0$. Near $z=e$, $|t|\le C|z-e|$
and $m>sm$. Choose $\eps_0$ so that
$\max\{1,m-1\}\eps_0<\tfrac12\min\{n-(m-1)\nu,sm\}$.
After multiplication by $K(z)$, the bound is integrable
at zero and infinity as well. The integral for $Q-\Cc(b)$
therefore converges absolutely and gives the stated upper bound.

We next prove the lower bound. Since the integrand is nonnegative,
it suffices to integrate over the fixed annulus $2\le|z|\le3$.
Here $\log2\le t\le\log3$ and $0<b<\nu$, whence
\[
3^{-\nu}b\log2\le X\le Y\le 3^{\eps_0}b\log3 .
\]
Thus $cb^{m-2}\le J'(\tau)\le Cb^{m-2}$ for $X\le\tau\le Y$,
where $c,C>0$ are independent of $b$ and $\eps$.
By \eqref{eq:bend}, $H(t)$ is uniformly bounded on this annulus.
Hence
$Y-X=e^{-bt}(1-e^{-H(t)})\ge c\eps b(1-b/\nu)$.
The mean value theorem then gives
$J(Y)-J(X)\ge c\eps b^{m-1}(1-b/\nu)$.
Integration against $K(z)$ proves the lower bound
in \eqref{eq:slowerr}.\qedhere
\end{proof}

\begin{proof}[Proof of Theorem~\ref{thm:rest}]
\pdfbookmark[2]{Proof of Theorem \getrefnumber{thm:rest}}{proof.rest}%
We first construct supersolutions for $q>sm$ with arbitrary $p$
and for the admissible cases with $q=sm$ and $p\ge0$.
We then prove necessity when $q=sm$ and $p\ge0$.
Finally, for $q=sm$ we reduce the case $p<0$ to $p=0$.

\smallskip
\noindent\textbf{Step 1.} We use the truncated powers of Lemma~\ref{lem:cap}.

If $q>sm$, choose $\beta\in\left(0,\frac{n-sm}{m-1}\right)$ so small that
$(p+q-m+1)\beta+q-sm>0$. Set $A=1$ and take $R$ sufficiently large
in \eqref{eq:capcondition}. This works for every $p\in\R$.

Suppose now that $q=sm$ and $p\ge0$. If $p>m-1-sm$, fix any
$\beta\in\left(0,\frac{n-sm}{m-1}\right)$, set $R=1$ and take $A$ small. If $p=m-1-sm$,
we need only find $0<\beta<\frac{n-sm}{m-1}$ such that
\[
 M\le\frac{\Cc(\beta)}{\beta^{sm}}.
\]
For $sm<m-1$, Lemma~\ref{lem:threshold} shows that the maximum
in \eqref{eq:threshold} is attained, so $M\le M_*$ suffices.
For $sm=m-1$, the quotient tends to $\Lambda$ as $\beta\downarrow0$,
so $M<\Lambda$ suffices. All these constructions give bounded
continuous supersolutions.

\medskip
\noindent\textbf{Step 2.} For necessity with $q=sm$ and $p\ge0$,
it remains to consider $p\le m-1-sm$. In particular, $sm\le m-1$.
Suppose that there is a nonconstant positive supersolution.
As in Section~\ref{sec:super}, subtract its infimum to obtain $v>0$
satisfying \eqref{eq:supersol} with $\inf v=0$.

\smallskip
\noindent\quad \textbf{Case (I). $q=sm<m-1$.}
We shall prove that $p=m-1-sm$ and $M\le M_*$.
Fix $\frac{n-sm}{m-1}<\nu<\frac{n}{m-1}$ and $0<\eps\le\eps_0$ in \eqref{eq:profile}.
Since $v(x)\ge c(1+|x|)^{-\frac{n-sm}{m-1}}$ by \eqref{eq:fund} and $\nu>\frac{n-sm}{m-1}$,
$v(x)/P_R(x)\to\infty$ as $|x|\to\infty$ for each fixed $R$. Thus
\[
 m_R=\min_{\R^n}v/P_R=v(y_R)/P_R(y_R)>0
\]
for some $y_R$. For each fixed $x$, $P_R(x)\to1$ as $R\to\infty$.
Thus $\limsup_{R\to\infty}m_R\le v(x)$ for every $x$. Taking the
infimum over $x$ gives $m_R\to0$. Since $P_R\le1$, we obtain
$v(y_R)\le m_R\to0$. Positivity and lower semicontinuity of $v$
now imply $|y_R|\to\infty$. For large $R$, $m_RP_R$ touches
$v$ from below globally at $y_R\ne0$. It is smooth near $y_R$,
has nonzero gradient there and belongs to $L^{m-1}_{sm}(\R^n)$.
Set $r=|y_R|$ and $e=y_R/r$ in Lemma~\ref{lem:slow}. By the
definitions of $b,Q$ and the homogeneity of the operator,
\[
 |D(m_RP_R)(y_R)|=\frac{b v(y_R)}{r},\qquad
 (-\Delta_m)^s(m_RP_R)(y_R)=\frac{v(y_R)^{m-1}}{r^{sm}}Q .
\]
Since $m_RP_R\le v$ globally, the observation in
Section~\ref{sec:contacts} bounds the operator at the lower
contact from above by $(-\Delta_m)^s(m_RP_R)(y_R)$.
The factors $r^{-sm}$ cancel because $q=sm$. By \eqref{eq:slowerr},
\[
 Mv(y_R)^{p+sm-m+1} b^{sm}\le Q
 \le\Cc(b)+C\eps b^{m-1}(1-b/\nu).
\]
For $0<b<\frac{n-sm}{m-1}$ we have $\Cc(b)/b^{sm}\le M_*$. For $b\ge\frac{n-sm}{m-1}$
we have $\Cc(b)\le0$. Dividing by $b^{sm}$ and using
$m-1-sm>0$ gives the uniform bound
\[
 Mv(y_R)^{p+sm-m+1}\le M_*+C\eps\nu^{m-1-sm}.
\]
For fixed $\eps>0$, the left-hand side would tend to infinity
as $R\to\infty$ if $p<m-1-sm$, since $v(y_R)\to0$. Hence $p=m-1-sm$.
The bound on $M$ is now independent of $R$, and letting
$\eps\downarrow0$ gives $M\le M_*$. Neither limit requires a
bound on $|y_R|/R$.

\smallskip
\noindent\quad \textbf{Case (II). $q=sm=m-1$.}
Now $0\le p\le m-1-sm$ forces $p=0$.
The preceding comparison alone gives only $M\le\Lambda$.
Indeed, by Lemmas~\ref{lem:threshold} and~\ref{lem:slow},
$M\le Q/b^{m-1}\le\Lambda+C\eps$ at the contact point.
For fixed $\frac{n-sm}{m-1}<\nu<\frac{n}{m-1}$ and $0<\eps\le\eps_0$, the scaled quantity
$Q$ depends on $r$ and $R$ only through $r/R$. As $r/R\to0$,
we have $b\to0$, so the lower bound in \eqref{eq:slowerr}
and Lemma~\ref{lem:threshold} give
\[
 \liminf_{r/R\to0}\frac{Q}{b^{m-1}}
 \ge\Lambda+c\eps>\Lambda .
\]
Thus small slopes at fixed $\eps$ do not exclude equality.
We use the logarithmic barrier in \eqref{eq:strictlog}.
Suppose that $M\ge\Lambda$. Take the smooth function $\psi$ of
Lemma~\ref{lem:powers}, which agrees with $-\log|x|$ outside $B_2$.
Outside a fixed ball,
\[
 (-\Delta_m)^s\psi(x)<\Lambda|x|^{-sm}\le M|D\psi(x)|^{m-1} .
\]
For $w_T=c(1+\psi/T)$ both sides acquire the same factor
$(c/T)^{m-1}$. Choose $c>0$ less than half the minimum of $v$ on
the closed ball. For all sufficiently large $T$, $w_T<v$ there
and $w_T$ tends to $-\infty$ at infinity.

If $v-w_T$ were negative somewhere, it would attain a negative
minimum at some $y$ outside the ball, since $v\ge0$ and
$w_T\to-\infty$ at infinity. A vertical translate of $w_T$ would
then touch $v$ from below globally at $y$, with nonzero gradient.
Since $p=0$, this would give
\[
 M|Dw_T(y)|^{m-1}\le(-\Delta_m)^s w_T(y)
 = (c/T)^{m-1}(-\Delta_m)^s\psi(y)<M|Dw_T(y)|^{m-1} .
\]
Thus $v\ge w_T$ everywhere. Letting $T\to\infty$ at each fixed
point yields $v\ge c$, contrary to $\inf v=0$. Hence $M<\Lambda$.

\medskip
\noindent\textbf{Step 3.} Let $q=sm$ and $p<0$.
Suppose that $u$ is a nonconstant positive supersolution and
set $u_*=\inf u$. By \eqref{eq:cut}, $w_h$ is a nonconstant
positive supersolution for $p=0$ with coefficient $M(u_*+h)^p$.
If $sm<m-1$, this contradicts Case~(I), since $0<m-1-sm$.

If $sm\ge m-1$, choose $\mu>0$, with $\mu<\Lambda$ when $sm=m-1$.
Step~1 with $p=0$ gives a bounded, continuous, nonconstant positive
supersolution $v$ of $(-\Delta_m)^s v=\mu|Dv|^{sm}$. Choose $c>0$
so large that $Mc^p\le\mu$. Since $p<0$, the function $u=c+v$
satisfies $Mu^p\le Mc^p\le\mu$. Thus $u$ is the required
supersolution. This completes the proof.
\end{proof}

\smallskip
\noindent\phantomsection\label{rem:example}%
\textit{A counterexample below the critical line.}\enspace
Take $n=m=3$, $s=1/3$, $M=\kappa=1$ and $(p,q)=(1/4,5/4)$.
Then $S(p,q)=11/2<6=n(m-1)$, yet $U(x)=\max\{1,|x|\}^{-1/2}$
is a nonconstant positive supersolution. Indeed, using
$\int_{\mathbb S^2}|e-r\omega|^{-4}\,d\omega=4\pi/(r^2-1)^2$
for $r>1$ and setting $r=t^2$ in \eqref{eq:C}, we obtain
\[
 \frac{\Cc(1/2)}{4\pi}
 =\int_1^\infty\frac{2t(t-1)}{(t+1)(t^2+1)^2}\,dt
 =\frac{1-\log2}{2}.
\]
In \eqref{eq:ratio} the radial exponent is zero and the coefficient
is $2^{9/4}\pi(1-\log2)>1$. Thus the first inequality in
\eqref{eq:BBS} alone does not imply constancy. The same $U$ works
on the critical line $p=3-2q$ for $1\le q\le3/2$, since the
exponent is $(q-1)/2$ and the coefficient is $2^{q+1}\pi(1-\log2)>1$.

\smallskip
When $q=sm=m-1$, the proof of Theorem~\ref{thm:rest} also gives
a criterion for a general positive function of $u$.

\begin{corollary}\label{cor:general}
Let $n>sm=m-1$ and $M>0$, and let $f$ be positive and continuous
on $(0,\infty)$. There exists a nonconstant positive viscosity
supersolution of $(-\Delta_m)^s u=Mf(u)|Du|^{m-1}$ in $\R^n$ if and only if
\[
 M\inf_{t>0} f(t)<\Lambda .
\]
It can be chosen bounded and continuous.
\end{corollary}
\begin{proof}
If $Mf(t)\ge\Lambda$ for all $t>0$, every such supersolution
satisfies $(-\Delta_m)^s u\ge\Lambda|Du|^{m-1}$ and is therefore
constant by Theorem~\ref{thm:rest}(ii) with $p=0$.
Otherwise, continuity gives $c,A>0$ and $0<\mu<\Lambda$ such that
$Mf(t)\le\mu$ for $c\le t\le c+A$. By Lemma~\ref{lem:threshold}
we may take $\beta>0$ so small that $\Cc(\beta)/\beta^{m-1}>\mu$.
With this $\beta$, amplitude $A$ and $R=1$, the function $U$
of Lemma~\ref{lem:cap} satisfies $(-\Delta_m)^s U\ge\mu|DU|^{m-1}$.
Take $u=c+U$.
\end{proof}

\section{Proof of Theorem~\ref{thm:floor}}\label{sec:floor}

\begin{proof}
For $u_*>0$, we derive the necessary conditions from \eqref{eq:cut}
and Theorems~\ref{thm:super} and~\ref{thm:rest} with $p=0$.
In most cases, we prove sufficiency using a single truncated power,
possibly shifted by $u_*$. In the two remaining cases, we use a lower envelope.

\smallskip
\noindent\textbf{Step 1. Necessity.} Let $u$ be a nonconstant positive
supersolution with $\inf u=u_*$. Suppose first that $u_*=0$.
For $q<sm$, Theorem~\ref{thm:super} gives $S(p,q)>n(m-1)$.
For $q\ge sm$, Theorem~\ref{thm:rest} leaves only the case
$q=sm=m-1$, $p<0$ to exclude. In this case, \eqref{eq:cut} gives
a nonconstant positive function $w_h$ satisfying
$(-\Delta_m)^s w_h\ge Mh^p|Dw_h|^q$ for every $h>0$. By
Theorem~\ref{thm:rest}(ii), we would have $Mh^p<\Lambda$
for every $h>0$, which is impossible since $Mh^p\to\infty$ as $h\downarrow0$.

Let $u_*>0$. For each $h>0$, the function $w_h$ in \eqref{eq:cut}
is positive with infimum zero. It is nonconstant and satisfies
$(-\Delta_m)^s w_h\ge\mu_h|Dw_h|^q$, where
\[
 \mu_h=\begin{cases}
 M(u_*+h)^p,&p<0,\\
 M u_*^p,&p\ge0 .
 \end{cases}
\]
Applying Theorem~\ref{thm:super} with $p=0$ gives $S(0,q)>n(m-1)$
when $0<q<sm$. Theorem~\ref{thm:rest}(iii) with $p=0$ excludes
$q=sm<m-1$. For $q=sm=m-1$, part~{\rm(ii)} of the same theorem
gives $\mu_h<\Lambda$ for every $h>0$. If $p<0$, then
$\mu_h\uparrow Mu_*^p$ as $h\downarrow0$, so $Mu_*^p\le\Lambda$.
If $p\ge0$, then $Mu_*^p=\mu_h<\Lambda$ for every $h>0$.

\medskip
\noindent\textbf{Step 2. Sufficiency.}\par\nopagebreak[4]

\step{Construction by a single truncated power}
Suppose first that $u_*=0$. Step~3 of the proof of
Theorem~\ref{thm:super} and Step~1 of the proof of
Theorem~\ref{thm:rest} give truncated powers in all admissible cases
except when $q=sm>m-1$ and $p<0$. In this range, if $p\ge m-1-sm$,
we have $p+sm-m+1\ge0$ and $\Cc(\beta)/\beta^{sm}\to\infty$ as
$\beta\downarrow0$ by Lemma~\ref{lem:threshold}. Thus we may
take $A=R=1$ and $\beta$ small in \eqref{eq:capcondition}.

For $u_*>0$ and $H>0$, set $\mu=M\max_{u_*\le t\le u_*+H}t^p$.
Whenever a truncated power $U$ of height $H$ satisfies
$(-\Delta_m)^s U\ge\mu|DU|^q$, the function $u=u_*+U$ satisfies
\eqref{eq:supersol} because $Mu^p\le\mu$.
We apply Lemma~\ref{lem:cap} to this auxiliary inequality with $p=0$ and $A=H$.
If $q<sm$ and $S(0,q)>n(m-1)$, then $q>m-1$ and
$\beta=\frac{sm-q}{q-m+1}\in\left(0,\frac{n-sm}{m-1}\right)$ by \eqref{eq:crit}.
In this case take $R$ sufficiently small.
If $q>sm$, take $0<\beta<\frac{n-sm}{m-1}$ so small that
$(q-m+1)\beta+q-sm>0$, and then take $R$ large.
If $q=sm>m-1$, then
$H^{m-1-q}\Cc(\beta)/\beta^q$ tends to infinity as $\beta\downarrow0$
by Lemma~\ref{lem:threshold}.
Finally, if $q=sm=m-1$ and $M u_*^p<\Lambda$, choose $H$ small
enough that $\mu<\Lambda$ and then choose $\beta$ so that
$\Cc(\beta)/\beta^{m-1}>\mu$. In each case \eqref{eq:capcondition} holds,
and $u_*+U$ has infimum $u_*$ since $U(x)\to0$ as $|x|\to\infty$.

\step{Construction by a lower envelope}
Two cases remain. In the first, $u_*=0$, $q=sm>m-1$ and
$p<m-1-sm$. In the second, $u_*>0$, $q=sm=m-1$, $p<0$
and $Mu_*^p=\Lambda$.

Fix $H>0$. We construct supersolutions whose infima decrease to
$u_*$ while their common value at the origin remains $u_*+H$.
Set
\[
 h_j=2^{-j}H,\qquad A_j=H-h_j,\qquad
 \mu_{h_j}=M(u_*+h_j)^p,\qquad j\ge1.
\]
Since $p<0$, we have $Mt^p\le\mu_{h_j}$ for $t\ge u_*+h_j$.
Take any sequence of positive radii $R_j\uparrow\infty$.
As $q=sm\ge m-1$, the first condition in \eqref{eq:capcondition}
with $p=0$ is automatic. For each $j$, choose
$0<\beta_j<\frac{n-sm}{m-1}$ so that
\begin{equation}\label{eq:env}
 A_j^{m-1-q}\frac{\Cc(\beta_j)}{\beta_j^q}\ge\mu_{h_j} .
\end{equation}
To see that this is possible, fix $j$ and let $\beta\downarrow0$.
By Lemma~\ref{lem:threshold}, $A_j^{m-1-q}\Cc(\beta)/\beta^q$ tends
to infinity in the first case. In the second, the limit is
$\Lambda=Mu_*^p>\mu_{h_j}$. Here $\mu_{h_j}\uparrow\Lambda$, but we need
no uniform gap below $\Lambda$ since we choose $\beta_j$ separately
for each $j$.

Set
\[
 u_j(x)=u_*+h_j+A_j\max\{1,|x|/R_j\}^{-\beta_j},
 \qquad u(x)=\inf_{j\ge1}u_j(x).
\]
Applying Lemma~\ref{lem:cap} with $p=0$ and $q=sm$ to
$u_j-u_*-h_j$ and using invariance under addition of constants,
we obtain in the viscosity sense
\[
 (-\Delta_m)^s u_j\ge\mu_{h_j}|Du_j|^q\ge M u_j^p|Du_j|^q.
\]

Given a compact set $K$, choose $N\ge2$ so that $K\subset B_{R_N}$.
For $j\ge N$ we have $u_j=u_*+H$ on $K$. Thus
\[
 u(x)=\min\{u_1(x),\ldots,u_{N-1}(x),u_*+H\},\qquad x\in K.
\]
In particular, the infimum over $j$ is attained at every point,
and $u$ is continuous. It is radially nonincreasing, with
$u_*<u(x)\le u(0)=u_*+H$. For each $j$, the bound $u\le u_j$
gives $\limsup_{|x|\to\infty}u(x)\le u_*+h_j$. Letting $j\to\infty$
yields $\lim_{|x|\to\infty}u(x)=u_*$.

Let $\phi$ touch $u$ from below at $x$ in $B_\rho(x)$.
Choose $i$ such that $u_i(x)=u(x)$. Since $u\le u_i$ everywhere,
$\phi$ also touches $u_i$ from below in the same ball.
The local integrals coincide. In the exterior integral,
$u(x)-u(y)\ge u_i(x)-u_i(y)$, so the monotonicity of $J$ gives
\[
(-\Delta_m)^s[\phi,u](x,\rho)
\ge (-\Delta_m)^s[\phi,u_i](x,\rho)
\ge Mu(x)^p|D\phi(x)|^q.
\]
This proves \eqref{eq:supersol}.
\end{proof}

\begin{remark}\label{rem:singlepower}
	In the two cases where the lower envelope is used in the proof of
	Theorem~\ref{thm:floor}, no single truncated power $U$ from
	Lemma~\ref{lem:cap} makes $u_*+U$ a supersolution.
Indeed, for $|x|>2R$ the truncation error is bounded by
$C|x|^{-n-sm}\int_{B_R}(AR^\beta|y|^{-\beta})^{m-1}\,dy$.
Since $(m-1)\beta<n$, this is $o(|x|^{-(m-1)\beta-sm})$.
Thus \eqref{eq:powerlaw} gives, as $|x|\to\infty$,
	\[
	\frac{(-\Delta_m)^s U}{|DU|^{sm}}
	=\frac{\Cc(\beta)}{\beta^{sm}}U^{m-1-sm}(1+o(1)).
	\]
In the first case, $u_*=0$, $q=sm>m-1$ and $p<m-1-sm$, so
the quotient is $o(U^p)$. In the second, $u_*>0$, $q=sm=m-1$,
$p<0$ and $Mu_*^p=\Lambda$. The quotient then tends to
$\Cc(\beta)/\beta^{m-1}<\Lambda$ by Lemma~\ref{lem:threshold},
whereas $M(u_*+U)^p\to\Lambda$. Thus \eqref{eq:supersol} fails
for large $|x|$ in both cases, since $u_*+U$ is smooth there
with nonzero gradient and can serve as its own local lower test.
\end{remark}

\begin{remark}
	The lower envelope construction also applies to more general
	nonlinearities. In the setting of Corollary~\ref{cor:general},
	a necessary condition for the existence of a nonconstant positive
	supersolution with infimum $u_*\ge0$ is
	\[
	M\inf_{u_*<t\le u_*+h}f(t)<\Lambda
	\qquad\text{for every }h>0.
	\]
Indeed, $w_h$ in \eqref{eq:cut} is positive with infimum zero.
If $\mu_h>0$, Theorem~\ref{thm:rest}(ii) with $p=0$ yields
$\mu_h<\Lambda$. If $\mu_h=0$, this is automatic since $\Lambda>0$.

The condition is also sufficient if $f$ is monotone on
$(u_*,u_*+\delta]$ for some $\delta>0$. If $f$ is nondecreasing,
choose $H\in(0,\delta]$ with $Mf(u_*+H)<\Lambda$. If $f$ is
nonincreasing, the infimum above equals $f(u_*+h)$ for each
$0<h\le\delta$, so take $H=\delta$. In either case $Mf<\Lambda$
on $(u_*,u_*+H]$. For $h_j=2^{-j}H$, continuity on each compact
interval $[u_*+h_j,u_*+H]$ gives
\[
 M\max_{u_*+h_j\le t\le u_*+H}f(t)<\Lambda,\qquad j\ge1.
\]
Use the left-hand side in place of $\mu_{h_j}$ in \eqref{eq:env}.
Since $u_j$ takes values in this interval, the lower envelope
constructed in the proof of Theorem~\ref{thm:floor} is a
nonconstant positive supersolution with infimum $u_*$.
\end{remark}

\section*{Acknowledgements}
This work was supported by the Natural Science Foundation of Heilongjiang
Province (Grant No.~PL2025A006) and the Program for Young Talents of Basic
Research in University of \mbox{Heilongjiang} Province (Grant No.~YQJH2025116). AI tools assisted with mathematical exploration and manuscript preparation. The authors carefully revised all AI-assisted content and take responsibility for the entire manuscript, including all mathematical statements and proofs.


\end{document}